\documentclass[notitlepage,11pt,reqno]{amsart}

\usepackage{amsopn,esint,nicefrac}
\usepackage{mathabx}
\usepackage[final]{hyperref}
\usepackage[T1]{fontenc}
\usepackage{graphicx}
\usepackage{cancel,pdfsync}
\usepackage{bbm}
\usepackage{tikz}
\usetikzlibrary{patterns} 
\usepackage{float}

\usepackage[utf8]{inputenc}
\usepackage{apptools}
\usepackage[margin=1in]{geometry}
\allowdisplaybreaks
\newcommand{\stkout}[1]{\ifmmode\text{\sout{\ensuremath{#1}}}\else\sout{#1}\fi}

\newcommand{\R}{\mathbb{R}}

\newcommand{\Rn}{\mathbb{R}^n}
\usepackage{graphicx,enumitem,dsfont,upgreek}
 \usepackage[dvips]{epsfig}
 \usepackage[mathscr]{eucal}
\usepackage{amscd}
\usepackage{amssymb,nicefrac}
\usepackage{amsthm}
\usepackage{amsmath}
\usepackage{latexsym}
\usepackage{dsfont}
\usepackage{upref}
\usepackage{hyperref}

\usepackage{color}
\theoremstyle{plain}

\newtheorem{thm}{Theorem}[section]
\theoremstyle{plain}
\newtheorem{lem}[thm]{Lemma}
\newtheorem{prop}[thm]{Proposition}
\newtheorem{cor}[thm]{Corollary}

\newtheorem{defi}[thm]{Definition}
\newtheorem{rem}{Remark}[section]
\theoremstyle{definition}
\newtheorem*{maintheorem*}{Main Theorem}
\newtheorem*{maincorollary*}{Main Corollary}
{%
\setcounter{enumi}{0}

\begin{enumerate}}%
{\end{enumerate} }

{%
\setcounter{enumi}{0}

\begin{enumerate}}%
{\end{enumerate} }

\newcommand{\norm}[1]{\ensuremath{\left\|#1\right\|}}

\newcommand{\cE}{\ensuremath{\mathcal{E}}}

\newcommand{\cV}{\ensuremath{\mathcal{V}}}

\newcommand{\dist}{{\rm dist}}

\newcommand{\Ld}{\ensuremath{L_{\Delta}}}

\newcommand{\rmd}{\ensuremath{\, {\rm d}}}

\newcommand{\dY}{\ensuremath{\, {\rm d}Y}}
\newcommand{\dZ}{\ensuremath{\, {\rm d}Z}}

\newcommand{\dx}{\ensuremath{\, {\rm d}x}}
\newcommand{\dy}{\ensuremath{\, {\rm d}y}}
\newcommand{\dz}{\ensuremath{\, {\rm d}z}}
\newcommand{\ds}{\ensuremath{\, {\rm d}s}}
\newcommand{\dr}{\ensuremath{\, {\rm d}r}}
\newcommand{\dt}{\ensuremath{\, {\rm d}t}}

\newcommand{\supp}{\ensuremath{\mathrm{supp}\,}}

\numberwithin{equation}{section} \allowdisplaybreaks

\title[Fine boundary regularity and Pohozaev identity for logarithmic Laplacian]{Fine boundary regularity and Pohozaev identity for the logarithmic Laplacian}

\begin{document}

\author{Aniket Sen}

\address{Indian Institute of Science Education and Research-Pune, Dr.\ Homi Bhabha Road, Pashan, Pune 411008, INDIA.}
\email{aniket.sen@students.iiserpune.ac.in}

\begin{abstract}
In this article we prove fine boundary regularity of the Dirichlet problem $L_{\Delta} u = f $ in $\Omega$, $u \equiv 0$ in $\mathbb{R}^n \setminus \Omega$, where $L_{\Delta}$ is the logarithmic Laplacian and $\Omega$ is a bounded $C^{1,1}$ domain. 
We show that $u/\ell^{1/2}(\delta)\vert_{\Omega}$ is $\log$-H\"older up to the boundary, where $\delta(x) = \dist(x, \partial \Omega)$ and $\ell$ is a logarithmic modulus of continuity.
We do this by establishing Harnack inequality in small balls with a constant independent of the radius, despite the lack of scale invariance of $L_{\Delta}$.
This boundary regularity serves as a key ingredient in the Pohozaev identity that we prove for semilinear Dirichlet problems in bounded strictly star-shaped $C^{1,1}$ domains and then use this identity to show a nonexistence result. 
\end{abstract}

\keywords{Pohozaev identity, boundary regularity, Harnack inequality, nonexistence}
\subjclass[2020]{35R11, 35B65, 35A01}

\maketitle


\section{Introduction and Results}
In this article, we study the logarithmic Laplacian defined by 
\begin{equation*}
\Ld u(x) := c_n \int_{\mathbb{R}^n} \frac{u(x) \mathbbm{1}_{B_1}(z) - u(x+z)}{|z|^n}  \dz + \varrho_n u(x),
\end{equation*}
where
$$
c_n:=\pi^{-\frac{n}{2}}\Gamma\left(\frac{n}{2}\right),
\qquad
\varrho_n:=2\log 2 + \psi\left(\frac{n}{2}\right)-\gamma.
$$
Here, $\Gamma$ is the Gamma function, $\psi=\frac{\Gamma'}{\Gamma}$ is the Digamma function, and $\gamma = -\Gamma ' (1)$ is the Euler-Mascheroni constant. 

The logarithmic Laplacian is the pseudo-differential operator with Fourier symbol $2 \log |\xi|$. 
Its study was initiated by Chen and Weth in \cite{CW19} where the authors developed a variational framework for the Dirichlet problem and studied the associated eigenvalue problem and small domain maximum principles. 
This operator can be seen as the first order expansion of the fractional Laplacian $(-\Delta)^s$ as $s \rightarrow 0^+$.

The logarithmic Laplacian is often used to study problems involving the fractional Laplacian in the small order limit, see for instance \cite{AS23, FJW22, HSS, JSW20, JSW26}.
Furthermore, we mention the recent works, \cite{DJS26} on the logarithmic p-Laplacian obtained as the derivative of $(-\Delta_p)^s$ at $s=0$ and \cite{CCW26a} on the fractional logarithmic Laplacian, obtained as the derivative of $(-\Delta)^s$ at $s\in (0,1)$. Very recently in \cite{CCW26b}, boundary regularity of the fractional logarithmic Laplacian has been studied.

The regularity theory for $L_\Delta$ is significantly weaker than that of $(-\Delta)^s$, since the kernel of $L_\Delta$ is only weakly singular and the operator is not scale invariant.
Regularity for nonlocal operators with kernels of critically low singularity was studied by Kassmann and Mimica in \cite{KM17} who showed that solutions are locally $\beta$-$\log$ H\"older continuous when the source term is bounded. However, this regularity is not enough to evaluate $\Ld u$ pointwise.
Feulefack and Jarohs in \cite{FJ23} proved that if the source term $f$ is in $C^{2m}$ then $u \in H_{\rm loc}^m(\Omega)$; in particular, $u$ is smooth in $\Omega$ if $f$ is smooth in $\Omega$.
Chang-Lara and Salda\~na in \cite{CLS24} showed that the solution $u$ of the Dirichlet problem is $1+\beta$-$\log$ H\"older continuous in $\Omega$, provided the source term $f$ is $1$-$\log$ H\"older continuous. With this regularity $\Ld u$ is defined pointwise.
When $f$ is H\"older, interior H\"older regularity along with a logarithmic improvement and a Harnack inequality were proved in \cite{BRSS26}. 

Chen and Weth in \cite{CW19} showed that solutions are continuous up to the boundary and satisfy $|u|\leq C\ell^{\beta}(\delta)$ for any $0<\beta< \frac{1}{2}$.
Optimal boundary decay was studied in \cite{HSLS}, who show that solutions satisfy $|u|\leq C\ell^{1/2}(\delta)$, which is optimal, and a Hopf-type lemma was also proved.
One of our chief investigations in this article is whether the function $u/\ell^{1/2}(\delta)$ has any higher regularity.

We study the Dirichlet problem
\begin{equation}\label{e1-lin}
 \begin{array}{rcll} \Ld u(x) &=&f(x)&\textrm{in }\Omega,
 \\[2mm]
u&=&0&\textrm{in } \Rn\setminus\Omega,\end{array}
\end{equation}
in a bounded $C^{1,1}$ domain $\Omega$. Our first main result establishes a log-H\"older regularity up to the boundary $\partial \Omega$ of the function $u/\ell^{\frac{1}{2}} (\delta)$, where 
$$\delta(x) = \dist (x, \partial \Omega) \quad \text{and }\quad \ell(r) := \begin{cases}
\dfrac{1}{|\log (\min \{r, 0.1\})|}\quad \text {if} \quad r>0
\\
\quad\quad\quad\,\, 0 \qquad\qquad\quad \text {if} \quad r=0.
\end{cases}
$$

We define the $\alpha$-$\log$-H\"older space $\mathcal{L}^{\alpha}$ as follows:
\begin{equation*}
\mathcal{L}^{\alpha}(\Omega):=\{ u : \Omega \rightarrow \R : \Vert u \Vert_{\mathcal{L}^{\alpha}(\Omega)} < \infty \},
\end{equation*}
where
$$\Vert u \Vert_{\mathcal{L}^{\alpha}(\Omega)} = \Vert u \Vert_{{L}^{\infty}(\Omega)}  + \sup _{x,y \in \Omega; x \neq y} \frac{|u(x) - u(y)|}{\ell^{\alpha}(|x-y|)} .$$
As shown in \cite[Lemma 7.1]{CLS24}, $( \mathcal{L}^{\alpha}(\Omega), \Vert \cdot \Vert_{\mathcal{L}^{\alpha}(\Omega)})$ is a Banach space for any $\Omega \subset \Rn$.
\begin{thm}[Boundary regularity]\label{bd-reg}
Let $\Omega$ be a bounded $C^{1,1}$ domain, 
$f \in C(\Omega)\cap L^\infty(\Omega)$, $u$ be a weak solution of \eqref{e1-lin}. Then there exists $\alpha \in \left(0, \frac{1}{2}\right)$ such that $u/\ell^{\frac{1}{2}} (\delta) \in \mathcal{L}^\alpha(\bar \Omega)$ and
$$\Vert u/\ell^{\frac{1}{2}} (\delta) \Vert_{\mathcal{L}^\alpha(\bar \Omega)} \leq C ( \Vert f \Vert_{L^\infty(\Omega)} + \Vert u \Vert_{L^\infty(\Omega)}),$$
for some constant $C$, where $\alpha, C$ depend only on $n, \Omega$.
\end{thm}
\begin{rem}\label{rem 1.1}
As we show in Lemma~\ref{counterex}, $u/\ell^{1/2}(\delta)$ need not be H\"older regular, in general. The example in Lemma~\ref{counterex} also shows that $\log$-H\"older regularity is the best one can expect.
\end{rem}

For the fractional Laplacian, Ros-Oton and Serra showed in \cite{ROS14a} that $u/\delta^{s}$ is H\"older continuous up to the boundary. This fine boundary regularity was later extended to mixed local nonlocal operators in \cite{BMS23} and fully nonlinear mixed local-nonlocal operators in \cite{MS26}. Our Theorem~\ref{bd-reg} is in the spirit of these results, but for the logarithmic Laplacian.

The proof of Theorem \ref{bd-reg} broadly follows the approach of \cite{ROS14a} which is inspired by a method of Krylov in \cite{Kry83}. A key step of the analysis is the oscillation estimate for $u/\ell^{1/2}(\delta)$(see Proposition \ref{oscillation}). To show this, we need to prove, among other things, that $\Ld \ell^{1/2}(\delta_0)$ is bounded in $\Omega$ near the boundary. This is where the assumption that $\Omega$ is $C^{1,1}$ becomes necessary.

We also show a Harnack inequality for the logarithmic Laplacian in small domains, which is another important tool for the proof of the oscillation lemma mentioned above. In the proof below, we allow $n\geq 1$ (which is an improvement to \cite{BRSS26} from $n\geq 2$) and the constant is independent of the radius of small balls. We believe that this version of the Harnack inequality would be of independent interest.

\begin{thm}[Harnack inequality]\label{harnack}
Let $u$ be a weak solution to $\Ld u(x) = f(x)$ in $\Omega$, $f\in C(\Omega) \cap L^\infty(\Omega)$ and $u \geq 0$ in $\Rn$. Then there exists $r_0 \in (0, 1)$ depending on $n$ and a constant $C>0$ depending on $n, r_0$ such that if $B_r\subset \Omega$ then
$$\sup_{B_{r/8}}u \leq C \left( \inf_{B_{r/8}}u + \Vert f \Vert_{L^\infty(B_r)} \right),$$
for all $r< r_0$.
\end{thm}

A Harnack inequality for the logarithmic Laplacian was obtained in \cite{BRSS26}, but there the constant was dependent on $r$, the radius of the ball in which the equation holds. Such a dependence is expected due to the lack of a scale invariance property of $\Ld$.
Our proof relies on a weak Harnack inequality from \cite{BRSS26}, while making the $r$-dependence explicit provided $r \leq r_0$, for some small $r_0$. For the other half of the Harnack inequality we follow an approach inspired by \cite{CS09}. The key observation is that rescaling $B_r$ to $B_1$ produces a large zero order term with coefficient $2|\log r|+\varrho_n$(see Lemma \ref{scaling lemma}). This term occurs in the two halves of the inequality with reciprocal powers, canceling each other, making the constant independent of $r$.
We also point out that our proof of Harnack inequality does not require the restriction $n\geq 2$, since it was required in \cite{BRSS26} to ensure $\varrho_n>0$, but the scaling ensures that the coefficient of the zero order term becomes positive for sufficiently small $r$. 

Next we study the semilinear Dirichlet problem for the logarithmic Laplacian
\begin{equation}\label{e1-semilin}
 \begin{array}{rcll} \Ld u &=&f(u)&\textrm{in }\Omega,
 \\[2mm]
u&=&0&\textrm{in } \Rn\setminus\Omega,\end{array}
\end{equation}
in a bounded $C^{1,1}$ domain $\Omega \subset \Rn$. Our primary goal here is to establish a Pohozaev identity for this operator.
For the Laplacian, the classical Pohozaev identity was first proved by S. I. Pohozaev in his seminal work \cite{Poh}. This identity has many consequences, particularly in the context of non-existence of non-trivial solutions and unique continuation properties. Ros-Oton and Serra established the Pohozaev identity for the fractional Laplacian $(-\Delta)^s$ in \cite{ROS14b}, see also \cite{ROSV} for extension to anisotropic integro-differential operators and \cite{B26} for extension to mixed local-nonlocal operators. Pohozaev identity for $\Ld$ was studied in \cite{CZ25}, where the domain was whole $\Rn$ and hence the boundary term is absent.

Our next main result is the Pohozaev identity for the logarithmic Laplacian in bounded strictly star shaped $C^{1,1}$ domains.
\begin{thm}[Pohozaev identity]\label{poh thm}
Let $\Omega$ be a strictly star shaped bounded $C^{1,1}$ domain, $f$ be a locally Lipschitz function, $u$ be a bounded weak solution of \eqref{e1-semilin}. Then $u/\ell^{\frac{1}{2}} (\delta) \in \mathcal{L}^\alpha(\bar \Omega)$ for some $\alpha \in \left(0, \frac{1}{2}\right)$ and the following identity holds
\begin{equation}\label{poh thm eqn}
2n\int_{\Omega} F(u) \dx -n \int_{\Omega} uf(u)\dx + 2\int_{\Omega}u^2\dx = 2 \int_{\partial \Omega} \left( \frac{u}{\ell^{1/2}(\delta)} \right)^2 (x \cdot \nu) \,\rmd \sigma(x),
\end{equation}
where $F(t) = \int_0^t f$ and $\nu$ is the outward unit normal to $\partial \Omega$.
\end{thm}

Similar to the case of the fractional Laplacian, we obtain a boundary term (an integral over $\partial \Omega$) which is completely local. That is,  although the function $u$ has to be defined over whole $\Rn$ in order to compute $\Ld u $ at any point, we can compute $\int_{\partial \Omega} \left( {u}/{\ell^{1/2}(\delta)} \right)^2 (x \cdot \nu) \,\rmd \sigma$ by knowing $u$ only in a neighbourhood of the boundary.
In our case, the function $ {u}/{\ell^{1/2}(\delta)}$ plays the role that was played by $\partial u / \partial \nu$ and $u/\delta^s$ which appear in the Pohozaev identities for the Laplacian and the fractional Laplacian, respectively.

The main obstacle in following the approach of \cite{ROS14b}, which relies on multiplying \eqref{e1-semilin} by $x\cdot\nabla u$ and on the identity $\frac{\mathrm{d}}{\mathrm{d}\lambda}\big|_{\lambda=1}u_\lambda=x\cdot\nabla u$, is the weak regularity properties for $\Ld$. As mentioned above, solutions gain only a logarithmic amount of regularity and are in general not differentiable, even in the interior of $\Omega$.
We therefore avoid $\nabla u$ by working with the dilations $u_\lambda$ and control difference quotients in $\lambda$. In particular, the estimate $\|u_\lambda-u\|_{L^2(\Omega)}^2=o(\lambda-1)$ in Lemma~\ref{L2 bound} replaces the use of $\nabla u$.
Furthermore, we need the precise behaviour of $\Ld u$ near $\partial \Omega$ (see \cite[Proposition 1.10]{ROS14b}). Also, the explicit one-dimensional computation of \cite[Proposition 1.11]{ROS14b} is not directly applicable here. These two issues are overcome by Proposition \ref{bd estimate} and Lemma \ref{poh bd final} respectively. Finally, since $\Ld$ is not scale invariant, the identity contains an additional term $2\int_\Omega u^2\,\dx$, which has no counterpart in the fractional case.

We would also like to explain why we restrict ourselves to strictly star-shaped domains, rather than general $C^{1,1}$ domains as in the case of the fractional Laplacian.
An argument analogous to that of \cite{ROS14b} would require localizing Proposition~\ref{poh 2}, which in turn requires the expression in Proposition~\ref{poh 2} to depend linearly on $x$. In \cite{ROS14b}, the left-hand side of the corresponding identity equals $\int_\Omega (x\cdot\nabla u)(-\Delta)^s u\,\mathrm{d}x$, which depend linearly on $x$. In our setting, $u$ need not be differentiable, so such an approach is not available.
Moreover, Proposition~\ref{poh 1}, which for the fractional Laplacian follows from an integration by parts valid in any domain, is obtained here using Lemma~\ref{L2 bound}. Our proofs require $u_\lambda$ to vanish outside $\Omega$, and hence use the star-shapedness of $\Omega$. Extending Theorem~\ref{poh thm} to general $C^{1,1}$ domains therefore remains an open problem.

It is possible to extend the Pohozaev identity when $f(u) = \sigma u \log|u|$, which is not locally Lipschitz. We show this in Proposition \ref{BZN poh}.  As a consequence of this Pohozaev identity, we obtain the following nonexistence result.

\begin{cor}\label{cor2}
Let $\Omega$ be a bounded strictly star shaped $C^{1,1}$ domain. If $\sigma > \frac{4}{n}$, then the problem 
\begin{equation}\label{appli}
 \begin{array}{rcll} \Ld u &=&\sigma u \log |u| &\textrm{in }\Omega, \\
u&=&0&\textrm{in } \Rn\setminus\Omega,\end{array}
\end{equation}
 does not admit any nontrivial bounded weak solution.
\end{cor}
The equation in \eqref{appli} was studied in \cite{HSS}. It occurs as the formal derivative of the nonlocal Brezis-Nirenberg problem at $s=0$. More general equations of similar type have been studied in \cite{AGV25} . In \cite{CZ25} it was studied on the whole $\Rn$ where nonexistence of nontrivial solutions has been established for $\sigma \neq \frac{4}{n}$ . Existence of solutions for $\sigma \in \left(0, \frac{4}{n} \right)$ has been established in \cite{AGV25, HSS}. Corollary \ref{cor2} partially answers an open problem  for the equation $\
\Ld u = f(x,u) +\sigma u \log |u|$ in $\Omega$, $u = 0$ in $\Rn \setminus \Omega$, for $f \equiv 0$ mentioned in \cite{AGV25}. The critical case $\sigma = \frac{4}{n}$ remains open due to the absence of an appropriate Hopf type lemma. For the logarithmic $p$-Laplacian, existence of a similar problem in the range $(0, \frac{p^2}{n}$ has been studied in \cite{AMP}.

The rest of the article is organized as follows. In Section $2$ we define weak and viscosity solutions, and recall some preliminary results. In Section $3$ we prove Harnack inequality(Theorem \ref{harnack}). In Section $4$, we prove fine boundary regularity(Theorem \ref{bd-reg}). In Section $5$, we study the behaviour of $\Ld u$ outside $\partial \Omega$ and in Section $6$ we prove Theorem \ref{poh thm} and Corollary \ref{cor2}. Finally, in the Appendix we prove two technical lemmas appearing in Section 4 and the example mentioned in Remark \ref{rem 1.1}.

\section{Definitions and Preliminaries}
Let $\mathbbm{H}(\Omega)$ denote the space of all measurable functions $u:\Rn \to \R$ with $u \equiv 0$ on $\Rn \setminus \Omega$ and
$$
\iint_{\stackrel{x,y \in \Rn}{\text{\tiny $|x-y|\leq 1$}}} \frac{(u(x)-u(y))^2}{|x-y|^n} \dx \dy <+\infty.
$$
 $\mathbbm{H}(\Omega)$ is a Hilbert space with inner product
\begin{equation}\label{energyfunc}
\mathcal{E}(u,v)=\frac{c_n}{2} \iint_{\stackrel{x,y \in \Rn}{\text{\tiny $|x-y|\leq 1$}}} \frac{(u(x)-u(y))(v(x)-v(y))}{|x-y|^n}
\dx \dy,
\end{equation}
and the induced norm $\norm{u}_{\mathbbm{H}(\Omega)}=\sqrt{\mathcal{E}(u,u)}$. We define the quadratic form associated with $\Ld$ by $\mathcal{E}_L: \mathbbm{H}(\Omega) \times \mathbbm{H}(\Omega) \rightarrow \R$
$$\mathcal{E}_L (u,v)= \mathcal{E}(u,v) - c_n
\iint_{\stackrel{x,y \in \R^n}{\text{\tiny $|x-y|\!\ge\! 1$}}} \frac{u(x)v(y)}{|x-y|^n} \dx \dy + \varrho_n \int_{\Rn}  u(x) v(x) \dx.
$$

To define the notion of solution we need the following spaces
\begin{align*}
L^1_0(\Rn)=\{u:\Rn\to \R\; \text{measurable satisfying}\; \int_{\Rn}\frac{|u(z)|}{(1+|z|)^n}\dz\,<\infty\}.
\end{align*}
By $\cV(\Omega)$ we denote the collection of all functions $v\in L^1_0(\Rn)$ that satisfy
$$\iint_{x,y\in\Omega, |x-y|\leq 1}\frac{|v(x)-v(y)|^2}{|x-y|^n}\dx\dy + \int_\Omega v^2(x)\dx< +\infty.$$
Note that $ \mathbb{H}(\Omega)\subset \cV(\Omega) $.

\begin{defi}[Weak Solution]\label{Defi-weak}
We say $u\in\cV(\Omega)$ is a weak subsolution to \eqref{e1-lin} if for all $\phi\in \mathbb{H}(\Omega), \phi\geq 0$, we have
$$\cE_L(u, \phi)\leq \int_{\Omega} f(x)\phi(x)\dx.$$
Similarly, $u$ is said to be a weak supersolution, if $-u$ is a subsolution and a weak solution if it is both a weak subsolution and supersolution.
\end{defi}

We introduce the notion of viscosity solution which will play the central role in our analysis.
\begin{defi}[Viscosity Solution]\label{Defi-vis}
Let $ f : \Omega \to \mathbb{R}$ be a continuous functions. A function $u : \Rn \to \mathbb{R}$ is a viscosity subsolution to 
$$
\Ld u = f \quad \text{in } \Omega,
$$
if $u \in L^1_0(\mathbb{R}^n)\cap USC(\Omega)$ and, for every test function $\varphi \in C^{0,\alpha}(\Omega)$ with $\alpha \in (0,1)$ and every point $x_0 \in \Omega$ such that $u(x_0) = \varphi(x_0)$ and $\varphi \ge u$ in some ball $B_\delta(x_0) \subset \Omega$, we have
$$
\Ld \varphi_\delta(x_0) \leq f(x_0),
$$
where $\varphi_\delta : \mathbb{R}^n \to \mathbb{R}$ is defined by
$$
\varphi_\delta(y) = 
\begin{cases} 
\varphi(y) & \text{for } y \in B_\delta(x_0), \\[2mm] 
u(y) & \text{for } y \notin B_\delta(x_0). 
\end{cases}
$$
A function $u : \R^n \to \mathbb{R}$ is a viscosity supersolution if $-u$ is a viscosity subsolution. Finally, $u$ is a viscosity solution if it is both a viscosity subsolution and supersolution in $\Omega$. 
\end{defi}

As defined in the introduction, $\ell : [0, \infty) \rightarrow [0, \infty)$ is the function $$\ell(r) = \begin{cases} \dfrac{1}{|\log \min\{r, 0.1 \} |} \quad\text{if } r>0,
\\
\qquad 0 \qquad \qquad \quad \,\,\, \text{ if } r=0.
\end{cases}$$
The truncation ensures that $\ell$ is a modulus of continuity. We use that this function satisfies the following two properties.
\begin{lem}\label{ell hom}
Let $\ell$ be as defined above. For any $a\geq 0$, there exists a constant $c(a)>0$ such that
$$\ell(ax) \leq c(a) \, \ell(x) \text{ for all } x \geq 0.$$
\end{lem}
\begin{proof}
Follows from the semi-homogeneity property of $\ell$ in \cite[Lemma 3.2]{CLS24}.
\end{proof}

\begin{lem}\label{ell ineq}
For any $b \geq a > 0$ and $\beta \in (0,2)$,  $$\left|\ell^{\beta}(b) - \ell^{\beta}(a) \right| \leq \frac{b-a}{b}.$$
\end{lem}

\begin{proof}
Since $\frac{\ell^{\beta}(t)}{t}$ is decreasing, if $b \geq a > 0$ then
\begin{equation*}
0 \leq \ell^{\beta}(b) - \ell^{\beta}(a) \leq \ell^{\beta}(b)\left(\frac{b-a}{b}\right) \leq \frac{b-a}{b}.
\end{equation*}
\end{proof}

We recall the following result from \cite{HSLS}.

\begin{thm}\label{bd-HSLS}
Let $\Omega$ be a bounded $C^{1,1}$ domain, $f\in L^{\infty}(\Omega)$, $u\in \mathcal{V}(\Omega) \cap L^{\infty}(\Rn)$ be a weak solution of \eqref{e1-lin}. Then $u \in C(\Rn)$ and there exists a constant $C>0$ depending on $n, \Omega$ such that
$$|u(x)| \leq C ( \Vert f \Vert_{L^\infty(\Omega)} + \Vert u \Vert_{L^\infty(\Omega)}) \ell^{1/2}(\delta(x)) \quad \text{for all}\quad x \in \Omega.$$ 
\end{thm}

We show a simple but useful scaling identity for the logarithmic Laplacian (see also \cite[Lemma A.3]{HSLS}).
\begin{lem}\label{scaling lemma}
Let $r>0$ and $u_r(x) = u(rx) $. If $u$ is a viscosity/weak solution to $\Ld u = f$ in $B_r$ then $u_r$ is a viscosity/weak solution to $$\Ld u_r = f(r \cdot) +2 \log r \, u_r \quad \text{in } B_1.$$
\end{lem}
\begin{proof} Let us first assume that $\Ld u(rx)$ exists pointwise. We know $c_n =\pi^{-\frac{n}{2}}\Gamma\left(\frac{n}{2}\right) =\frac{2}{|S^{n-1}|}$. Then we obtain,
\begin{align*}
\Ld u_r(x)&= c_n \int_{\mathbb{R}^n} \frac{u_r(x) \mathbbm{1}_{B_1}(z) - u_r(x+z)}{|z|^n}  \dz + \varrho_n u_r(x)
\\
&=c_n \int_{\mathbb{R}^n} \frac{u(rx) \mathbbm{1}_{B_1}(z) - u(rx+rz)}{|z|^n}  \dz + \varrho_n u(rx)
\\
&=c_n \int_{\mathbb{R}^n} \frac{u(rx) \mathbbm{1}_{B_r}(y) - u(rx+y)}{|y|^n}  \dy + \varrho_n u(rx)
\\
&=c_n \int_{\mathbb{R}^n} \frac{u(rx) \mathbbm{1}_{B_1}(y) - u(rx+y)}{|y|^n}  \dy + \varrho_n u(rx) +c_n u(rx) \int_{\mathbb{R}^n} \frac{\mathbbm{1}_{B_r}(y) - \mathbbm{1}_{B_1}(y)}{|y|^n}  \dy
\\
&=\Ld u(rx) +c_n u(rx) |S^{n-1}| \log r
\\
&=\Ld u(rx) +2 u(rx) \log r.
\end{align*}
When $u$ is a viscosity/weak solution, repeating the above calculations after scaling the test functions give the result.
\end{proof}
We conclude this section by establishing a link between weak and viscosity solutions proved in \cite[Proposition 2.4]{BRSS26}, enabling the application of viscosity solution results to weak solutions.

\begin{prop}\label{weakimpliesvisc}
Let $u \in \cV(\Omega) \cap USC(\Omega)$ be a weak subsolution of \eqref{e1-lin}, and $f\in C(\Omega)$ . Then $u$ is a viscosity subsolution to \eqref{e1-lin}. Similar conclusion holds for weak supersolutions and solutions.
\end{prop}

\section{Proof of Harnack inequality}
In this section we prove  Harnack inequality for the logarithmic Laplacian in small balls, where the constant is independent of $r$, the radius of the ball.

\begin{proof}[Proof of Theorem \ref{harnack}]
Let $B_r \subset \Omega$. For $x\in B_1$, $\Ld u(rx) =f(rx)$. Define $v(x) := u(rx)$. By Lemma \ref{scaling lemma}, for $r<1$
\begin{equation}\label{harnack e1}
L v(x) +(2|\log r| +\varrho_n)v(x)=f(rx) \text{ in } B_1, 
\end{equation}
where we denote $Lv(x) := c_n\int_{\Rn}\frac{v(x) \mathbbm{1}_{B_1}(z) - v(x+z)}{|z|^n} \dz$.
Let $\rho_r := 2|\log r| +\varrho_n$. From the proof of weak Harnack inequality \cite[Theorem 4.1]{BRSS26} we have, 
\begin{equation}\label{harnack e1.1}
\Vert v \Vert_{L_0^1(\Rn)} \leq C(1+\rho_r) \inf_{B_{1/8}} v + \Vert f \Vert_{L^\infty(B_r)}.
\end{equation}
Claim: There exists a constant $C$ depending only on $n$ such that  
\begin{equation}\label{harnack e1.2}
\sup_{B_{1/8}} v \leq \frac{C}{\rho_r} \left( \Vert v \Vert_{L_0^1(\Rn)} + \Vert f \Vert_{L^\infty(B_r)} \right).
\end{equation}

Let $M:= \max_{\bar{B}_{3/4}} (\frac{3}{4} - |x|)^n v(x)$. If $v \equiv 0$ in ${B}_{3/4}$ the claim is true. If not, then by continuity of $v$, $M$ is attained at a point $x_0 \in {B}_{3/4}$.
Let $d=\frac{3}{4} - |x_0|$, then $v(x_0) = \frac{M}{d^n}$. For $x \in {B}_{1/8}$, 
$$v(x) \leq M \left(\frac{3}{4}-|x|\right)^{-n} 
\leq M\left(\frac{3}{4}- \frac{1}{8}\right)^{-n}= \left(\frac{8}{5}\right)^n M.$$
To prove the claim, it is now enough to show that 
$$M \leq \frac{C}{\rho_r} \left(\Vert v \Vert_{L_0^1(\Rn)} + \Vert f \Vert_{L^\infty(B_r)} \right).$$
Let $\varphi(x) = M(\frac{3}{4} - |x|)^{-n}$. $\varphi \in C^2(B_{3/4})$ and touches $v$ from above at $x_0$. Since $v$ is a viscosity (sub)solution of \eqref{harnack e1}, 
$$L \varphi_\delta (x_0) + \rho_r v(x_0) \leq f(r x_0),$$
where $$\varphi_\delta(x) = \begin{cases} \varphi(x) \text{ if } x \in B_\delta(x_0),\\ v(x) \text{ otherwise},\end{cases}$$ for some $\delta>0$ to be chosen later. Since $v(x_0) = M d^{-n}$, we have,
\begin{align}\label{harnack e2}
\rho_r M d^{-n} &\leq f(rx_0) - c_n\int_{\Rn} \frac{\varphi_\delta(x_0) \mathbbm 1_{B_1} (z) - \varphi_\delta(x_0+z)}{|z|^n} \dz \nonumber
\\
&\leq c_n\int_{ \{ |z| < \delta\} } \frac{\varphi(x_0+z)  - \varphi(x_0)}{|z|^n} \dz + c_n\int_{ \{|z| \geq \delta\} } \frac{v(x_0 +z) -v(x_0) \mathbbm 1_{B_1} (z)  }{|z|^n} \dz + \Vert f \Vert_{L^\infty(B_r)} \nonumber
\\
&\:= c_n(I_1 + I_2) + \Vert f \Vert_{L^\infty(B_r)}. 
\end{align}
Now fix $\delta = \frac{d}{2}$. Then $\varphi \in C^2 ( B_\delta(x_0) )$ and for $|z| < \delta$, there exists $\xi \in B_\delta(x_0) $ such that
$$\varphi(x_0 +z) - \varphi(x_0)= \varphi'(\xi) |z| = Mn(\frac{3}{4} - |\xi|)^{-n-1} |z|.$$ 
Since $\frac{3}{4} - |\xi| \geq \frac{d}{2}$ we have,
\begin{align*}
I_1 &\leq M n \left[\frac{d}{2}\right]^{-n-1} \int_{ \{|z|<\delta\} } |z|^{1-n} \dz
\\
&= M n \left[\frac{d}{2}\right]^{-n-1} |S^{n-1}| \delta
\\
&= n2^n|S^{n-1}| M d^{-n}.
\end{align*}
Since $v \geq 0$ and $2\delta = d \leq \frac{3}{4}$ we have,
\begin{align*}
I_2 &= \int_{ \{|z| \geq \delta\} } \frac{v(x_0 +z) -v(x_0) \mathbbm 1_{B_1} (z)  }{|z|^n} \dz
\\
&\leq \int_{ \{|z| \geq \delta\} } \frac{v(x_0 +z)}{|z|^n} \dz
\\
&\leq C \delta^{-n}\int_{ \{1>|z| \geq \delta\} } \frac{v(x_0 +z)}{ 1 + |x_0+z|^n} \dz +
\int_{ \{|z| \geq 1\} } \frac{v(x_0 +z)}{ 1 + |x_0+z|^n} \dz
\\
&\leq Cd^{-n} \Vert v \Vert_{L_0^1(\Rn)}.
\end{align*}
Substituting the estimates of $I_1$ and $I_2$ in \eqref{harnack e2} we have
\begin{align*}
\rho_r M d^{-n} &\leq n2^n|S^{n-1}| M d^{-n} + Cd^{-n} \Vert v \Vert_{L_0^1(\Rn)}+ \Vert f \Vert_{L^\infty(B_r)}.
\end{align*}
Observe that $\rho_r \rightarrow \infty$ as $r \rightarrow 0$. Therefore we can choose $r_0$ small enough such that $\rho_r > \max\{ 2n2^n|S^{n-1}|, 1 \}$ for each $r\leq r_0$. Then,
$$M \leq C \left(  \frac{\Vert v \Vert_{L_0^1(\Rn)}}{\rho_r} + \frac{\Vert f \Vert_{L^\infty(B_r)} d^n}{\rho_r} \right) \leq \frac{C}{\rho_r} \left(\Vert v \Vert_{L_0^1(\Rn)} + \Vert f \Vert_{L^\infty(B_r)} \right),$$
proving the claim. 

Since $\rho_r >1$, from \eqref{harnack e1.1} we have
$$\Vert v \Vert_{L_0^1(\Rn)} \leq C\rho_r \inf_{B_{1/8}} v + \Vert f \Vert_{L^\infty(B_r)}.$$
Combining this with \eqref{harnack e1.2} we get the Harnack inequality for $u$.
\end{proof}
\section{Proof of fine boundary regularity}
In this section we study the regularity of $u/\ell^{1/2}(\delta)$ in $\Omega$. More precisely, we show that the function $u/\ell^{1/2}(\delta) \vert_{\Omega}$ has an $\mathcal{L}^{\alpha}(\bar \Omega)$ extension, which is stated in Theorem \ref{bd-reg}.

The following two lemmas will be used to prove Theorem \ref{bd-reg}. Their proofs are deferred to the Appendix.  
\begin{lem}\label{bar-subsol}
Let $r>0$ and define $\varphi_1 (x) = \mathbbm{1}_{B_r}(x) \ell^{1/2} (r-|x|)$. Then there exists $\rho_0>0$ such that for all $r \leq \rho_0$, there is a constant $ \hat C>1$, depending only on $n$, such that for all $x \in B_r$
$$\frac{\ell^{-1/2}(r)}{\hat C} \leq \Ld \varphi_1 (x) \leq \hat C \ell^{-1/2}(r).$$
\end{lem}

\begin{lem}\label{1D bound}
Let $\tau \in (0, \rho_0/2)$,  where $\rho_0$ is given by Lemma~\ref{bar-subsol} and $e \in S^{n-1}$ be any unit vector. There exists a constant $ C$, depending only on $n$ and $\rho_0$, such that
$$I(\tau) = \left| \int_{B_{\rho_0/2}} \frac{ \ell^{1/2}(\tau)  -  \ell^{1/2}((\tau + e\cdot z)_+)}{|z|^n}  \dz  \right| \leq C \quad \text{for all } \tau \in (0, \rho_0/2).$$
\end{lem}

Next we define the relevant sets near the boundary for our oscillation estimates. To do so, we borrow the notations from \cite{ROS14a}.

\begin{defi}
Let $\upkappa \in \left(0, \frac{1}{64}\right)$ be a fixed small constant and let $\upkappa' = \frac{1}{2}+ 2\upkappa$. Given a point $x_0 \in \partial \Omega$ and $R>0$, define
$$D_R= D_R(x_0) = B_R (x_0) \cap \Omega,$$
and
$$D_{\upkappa' R}^+ = D_{\upkappa' R}^+ (x_0) = B_{\upkappa' R} (x_0) \cap \{ x\in \Omega : (x_0-x)\cdot \nu(x_0) \geq 2\upkappa R \},$$
where $\nu(x_0)$ is the outward unit normal at $x_0$. By $C^{1,1}$ regularity of $\Omega$, there exists $\rho_0>0$ depending only on $\Omega$ such that the following inclusions hold for each $x_0 \in \partial \Omega$ and $R \leq \rho_0$:
\begin{equation}\label{defi e1}
B_{\upkappa R}(y) \subset D_R(x_0) \quad \text{ for all } y \in D_{\upkappa'R}^+ (x_0),
\end{equation}
and
\begin{equation}\label{defi e2}
B_{4\upkappa R}(y_0 - 4\upkappa R \nu(y_0)) \subset D_R (x_0) \quad \text{and} \quad B_{\upkappa R}(y_0 - 4 \upkappa R \nu(y_0)) \subset D_{\upkappa' R}^+(x_0),
\end{equation}
for all $y \in D_{R/2}$, where $y_0 \in \partial \Omega$ is the unique boundary point satisfying $|y-y_0|= \dist (y, \partial \Omega)$. Since $R \leq \rho_0$, $y \in D_{R/2}$ is close enough to $\partial\Omega$ such that $y_0 - 4 \upkappa R \nu(y_0)$ lies on the line joining $y$ and $y_0$.
\end{defi}

\begin{rem}\label{rho_remark}
In the remaining part of this article, we assume $\rho_0$ to be small enough so that $\Omega$ satisfies uniform interior and exterior ball conditions with radius $\rho_0$, the first eigenvalue $\lambda_1^L(B_{\rho_0}) >0$ and maximum principle (\cite[Corollary 1.9]{CW19}) and Harnack inequality (Theorem \ref{harnack}) holds in $B_{\rho_0}$ and any of its subset.
\end{rem}

The first and main step towards Theorem \ref{bd-reg} is the following proposition:
\begin{prop}\label{oscillation}
Let $\Omega$ be a bounded $C^{1,1}$ domain, and $u$ be such that $|\Ld u| \leq K$ in $\Omega$ for some constant $K$ and $u = 0 $ in $\Rn \setminus \Omega$. Then there exist constants $\alpha \in (0, \frac{1}{2})$ and $C$ depending only on $\Omega$ such that 
\begin{equation}\label{osc eq}
\sup_{D_R} \frac{u}{\ell^{1/2} (\delta)} - \inf_{D_R} \frac{u}{\ell^{1/2} (\delta)} \leq C (K+ \Vert u \Vert_{L^\infty(\Omega)}) \ell^{\alpha}(R),
\end{equation}
for all $R \leq \rho_0$.
\end{prop}
We need three key preliminary lemmas \ref{L prelim1}, \ref{L prelim2} and \ref{L prelim3} to prove this proposition. These results are inspired by \cite[Lemmas 3.6, 3.7 and 3.9]{ROS14a}. However, our estimates differ substantially from those in \cite{ROS14a} in several places, primarily due to the distinct nature of our current setting.
\begin{lem}\label{L prelim1}
Let $\Omega$ be a bounded $C^{1,1}$ domain, and $u$ be such that $u \geq 0$ in $\Rn$, $u=0$ in $\Rn \setminus \Omega$ and $|\Ld u| \leq K$ in $D_R$ for some constant $K$ and $R \leq \rho_0$. Then there exists a positive constant $C$ depending on $\Omega$ such that
$$\inf_{D_{\upkappa' R}^+} \frac{u}{\ell^{1/2} (\delta)} \leq C\left(  \inf_{D_{R/2}} \frac{u}{\ell^{1/2} (\delta)} + K \ell^{1/2}(R) \right) .$$
\end{lem}
\begin{proof}
\emph{Step 1:} We first consider the case $K=0$. Let $m = \inf_{D_{\upkappa' R}^+} \frac{u}{\ell^{1/2} (\delta)} \geq 0$. We have $u \geq m\ell^{1/2} (\delta)$ on $D_{\upkappa'R}^+$. For any $y \in D_{R/2}$, either $y \in D_{\upkappa'R}^+$ or $\delta(y) < 4 \upkappa R$. In the former case it follows from definition of $m$ that $m \leq \frac{u}{\ell^{1/2}(\delta)}$.

Let $\delta(y) < 4\upkappa R$. Let $y_0$ be the closest point to $y$ on $\partial \Omega$ and $\tilde y = y_0 - 4\upkappa R \nu(y_0)$. By \eqref{defi e2}, we have $B_{4\upkappa R}(\tilde y) \subset D_R$ and $B_{\upkappa R}(\tilde y) \subset D_{\upkappa' R}^+$.

Define $\varphi(x) := C_1 m \varphi_1(x-\tilde y) + \mathbbm{1}_{B_{4\upkappa R}^c (\tilde y)}(x) u(x)$ for some constant $C_1$ to be fixed later, where $\varphi_1$ is the function as defined in Lemma \ref{bar-subsol} for $r= 4\upkappa R$. 
By Lemma \ref{bar-subsol}, for $x \in B_{4\upkappa R} (\tilde y)$,
\begin{align}\label{Pr1 e1}
\Ld \varphi(x) &= C_1 m \Ld \varphi_1(x-\tilde y) -c_n \int_{B^c_{4\upkappa R} (\tilde y)} \frac{u(y) }{|x-y|^n} \dy \nonumber
\\
&\leq C_1 \hat C m \ell^{-1/2}(4\upkappa R) -  c_n \int_{B^c_{4\upkappa R} (\tilde y)} \frac{u(y) }{|x-y|^n} \dy.
\end{align}
By a change of variables $y=\tilde y + 4 \upkappa R z$ and $v(z) = u(\tilde y + 4\upkappa R z)$, there exists $x' \in B_1$ such that 
\begin{align*}
 \int_{B^c_{4\upkappa R} (\tilde y)} \frac{u(y) }{|x-y|^n} \dy&=  \int_{B_{1}^c} \frac{v(z) }{|x'-z|^n}\dz \nonumber
\\
&\geq  \int_{B_{1}^c} \frac{v(z) }{(1+|z|)^n}\dz \nonumber
\\
&\geq  \Vert v \Vert_{L_0^1(\Rn)} - \int_{B_{1}} \frac{v(z) }{(1+|z|)^n}\dz \nonumber
\\
&\geq  \Vert v \Vert_{L_0^1(\Rn)} - |B_1| \sup_{B_1} v \nonumber
\\
&\geq \left(1-\frac{C}{\rho_{4 \upkappa R}} \right) \Vert v \Vert_{L_0^1(\Rn)},
\end{align*}
where $\rho_{4 \upkappa R} := 2|\log {4 \upkappa R}| +\varrho_n$ and the last line follows from \eqref{harnack e1.2} since $\Ld u\leq 0$ in $B_{32\upkappa R}(\tilde y)$. The constant $C$ depends only on $n$. By ensuring $\rho_0$ small such that $\left(1-\frac{|B_1|}{\rho_r} \right) \geq \frac{1}{2}$ we have,
\begin{equation}\label{Pr1 e2}
c_n \int_{B^c_{4\upkappa R} (\tilde y)} \frac{u(y) }{|x-y|^n} \dy \geq \frac{c_n}{2} \Vert v \Vert_{L_0^1(\Rn)}.
\end{equation}
Since $\tilde y \in D_{\upkappa' R}^+$, 
$$v(0) = u(\tilde y) \geq m \ell^{1/2} (\delta(\tilde y)) = m \ell^{1/2} (4 \upkappa R),$$
and from the proof of Harnack inequality, in particular \eqref{harnack e1.2}, we have
\begin{equation}\label{Pr1 e3}
\Vert v \Vert_{L_0^1(\Rn)} \geq \frac{\rho_{4\upkappa R}}{C}v(0) \geq C m  \rho_{4\upkappa R}  \ell^{1/2} (4 \upkappa R) \geq C m \ell^{-1/2} (4 \upkappa R).
\end{equation}
By \eqref{Pr1 e1}, \eqref{Pr1 e2} and \eqref{Pr1 e3} we have, for $x\in B_{4\upkappa R} (\tilde y)$,
\begin{align*}
\Ld \varphi (x) \leq (C_1 \hat C - C)m \ell^{-1/2} (4 \upkappa R).
\end{align*}
Now, fix $C_1 = C/\hat C$, then
$$\Ld \varphi (x) \leq 0 \text{ in } B_{4\upkappa R} (\tilde y)$$
and by maximum principle, $u\geq \varphi$ in $B_{4\upkappa R} (\tilde y)$, and in particular
$u \geq C_1 m \ell^{1/2} (\delta)$  on the line segment joining $\tilde y$ and $y_0$ which contains $y$, since $\delta(y) < 4\upkappa R$. Therefore
\begin{equation}\label{P1 e1}
\inf_{D_{\upkappa' R}^+} \frac{u}{\ell^{1/2}(\delta)} \leq C \inf_{D_{R/2}} \frac{u}{\ell^{1/2}(\delta)}.
\end{equation}

\emph{Step 2:} If $K>0$, let $\tilde u$ be the solution of
$$\Ld \tilde u = 0 \text{ in } D_R \quad \text{and} \quad \tilde u = u \text{ in } \Rn \setminus D_R.$$
Since $\lambda_1^L(D_R) >0$,  $\mathbb{H}(D_R)$ is a Hilbert space with the inner product given by $\mathcal{E}_L$. Therefore existence of such a function can be shown by a standard application of Riesz representation theorem. By Step 1, \eqref{P1 e1} holds for $\tilde u$. Define $w= \tilde u - u$. Then $|\Ld w|\leq K$ in $D_R$ and $w=0$ in $\Rn \setminus D_R$. Fix any $x' \in D_R$, and let $z_0 \in \partial \Omega$ such that $|z_0 - x'| = \delta(x')$. There exists $B_{R}(z)$ such that $\bar B_{R}(z) \cap \bar \Omega = \{ z_0 \}$.

Let $w^*$ be the Kelvin transform of $w$ with respect to $B_{R}(z)$.
That is,
$$x^* = z + R^2 \frac{x-z}{|x-z|^2},  \quad \text{and} \quad w^*(x) = R^n |x-z|^{-n} w(x^*) ,\, x\neq z.$$
Then by \cite[Lemma 3.5]{HSLS} $|\Ld w^*|\leq C(K + \Vert w \Vert_{L^{\infty}(\Rn)}):= M$ in $D_R^*$. 

By comparison using the barrier from Lemma \ref{bar-subsol}, we obtain
$$\Vert w \Vert_{L^{\infty}(\Rn)} \leq \hat{C} K \ell^{1/2}(R)\,\Vert \varphi_1 \Vert_{L^\infty}\leq \hat{C} K \ell(R) \leq CK,$$
hence $M \leq CK$.

Recall the function $\varphi_1$ from Lemma \ref{bar-subsol}. We know $\Ld \varphi_1 (\cdot -z) \geq \ell^{-1/2}(R)$ in $B_R(z)$.
Define $v(x) = M\ell^{1/2}(R)\varphi_1(x-z) - w^*(x)$. Then $\Ld v \geq 0$ in $D_R^*$. Outside $D_R^*$, $w^*=0$ and $\varphi_1 \geq 0$, hence $v\geq 0$. Therefore, by maximum principle, $w^*(x) \leq M \ell^{1/2}(R) \varphi_1(x-z)$ for all $x \in D_R^{*}$. Therefore, for any $x \in D_R$,
$$|w(x)| = |w^*(x^*)|\left( \frac{|x^* - z|}{R}\right)^{n} \leq M \ell^{1/2}(R) \ell^{1/2}(R-|x^*-z|) \leq CK \ell^{1/2}(R) \ell^{1/2}(|x-z_0|).$$
For $x=x'$, $|w(x')| \leq CK \ell^{1/2}(R) \ell^{1/2}(\delta(x'))$. This is true for any $x'\in D_R$. Then, the result follows.

\end{proof}

\begin{lem}\label{L prelim2}
Let $\Omega$ be a bounded $C^{1,1}$ domain, and $u$ be such that $u \geq 0$ in $\Rn$ and $|\Ld u| \leq K$ in $D_R$ for some constant $K$ and $R \leq \rho_0$. Then there exists a positive constant $C$ depending on $\Omega$ such that
$$\sup_{D_{\upkappa' R}^+} \frac{u}{\ell^{1/2} (\delta)} \leq C\left(  \inf_{D_{\upkappa' R}^+} \frac{u}{\ell^{1/2} (\delta)} + K \ell^{1/2}(R) \right) .$$
\end{lem}
\begin{proof}
\emph{Step 1:} First consider the case $K=0$. For each $y \in D_{\upkappa' R}^+$ we have $B_{\upkappa R} (y) \subset D_R$ and hence $\Ld u = 0$ in $B_{\upkappa R}(y)$. By Theorem \ref{harnack},
$$\sup_{B_{\upkappa R /8}(y)} u \leq C \inf_{B_{\upkappa R /8}(y)} u.$$
By \eqref{defi e1} $\upkappa R/2 \leq \delta< R$, and $\ell(R)\leq C \ell(\upkappa R/2)$ for some constant $C$. Therefore,
$$\sup_{B_{\upkappa R /8}(y)} \frac{u}{\ell^{1/2} (\delta)} \leq C \inf_{B_{\upkappa R /8}(y)} \frac{u}{\ell^{1/2} (\delta)}  .$$
 Then by covering $D_{\upkappa'R}^+$ by a finite number of balls independent of $R$, $B_{\upkappa R/8}(y_i)$ for all $R \leq \rho_0$, the result follows.
 
 \emph{Step 2:} when $K>0$, by using a similar argument as in Step 2  in the proof of Lemma \ref{L prelim1} the result follows. 
\end{proof}

\begin{lem}\label{L prelim3}
Let $\Omega$ be a bounded $C^{1,1}$ domain, and $\delta_0 = \delta \mathbbm{1}_{\Omega}$ be the distance function in $\Omega$ extended by $0$ outside $\Omega$. Then $$|\Ld \ell^{1/2}(\delta_0)| \leq C \text{ in } \Omega_{\rho_0},$$
where $C>0$ is a constant depending only on $\Omega$ and $\Omega_{\rho_0} =  \{x \in \Omega: \delta(x) < \rho_0 \} $. 
\end{lem}
\begin{proof}
Each point of $\Omega_{\rho_0}$ belongs to $B_{\rho_0}(x_0)$ for some $x_0 \in \partial \Omega$. Fix a point $x_0 \in \partial \Omega$ and denote, for $\rho>0$, $B_\rho= B_\rho(x_0)$.  Instead of proving $\Ld \ell^{1/2}(\delta_0) \in L^{\infty} (B_{\rho_0} \cap \Omega)$, we can equivalently prove that 
$$\int_{B_{2\rho_0}} \frac{ \ell^{1/2}(\delta_0(x)) \mathbbm{1}_{B_1(x)}(y) -  \ell^{1/2}(\delta_0(y))}{|x-y|^n} \dy = \int_{B_{2\rho_0}} \frac{ \ell^{1/2}(\delta_0(x))  -  \ell^{1/2}(\delta_0(y))}{|x-y|^n} \dy  $$
is bounded uniformly for all $x \in \Omega \cap B_{\rho_0}$. This is because the difference 
\begin{align*}
\frac{1}{c_n} \Ld \ell^{1/2}(\delta_0(x)) \, &- \,  \int_{B_{2\rho_0}} \frac{ \ell^{1/2}(\delta_0(x)) \mathbbm{1}_{B_1(x)}(y) -  \ell^{1/2}(\delta_0(y))}{|x-y|^n} \dy 
\\
&\quad = \frac{\varrho_n}{c_n} \ell^{1/2}(\delta_0(x)) + \int_{\Rn \setminus B_{2\rho_0}} \frac{ \ell^{1/2}(\delta_0(x))\mathbbm{1}_{B_1(x)}(y)  -  \ell^{1/2}(\delta_0(y))}{|x-y|^n} \dy ,
\end{align*}
is uniformly bounded in $\Omega \cap B_{\rho_0}$, since $\ell^{1/2}(\delta_0(x))  -  \ell^{1/2}(\delta_0(y))$ vanishes outside $B_1 \cup \Omega$, hence it has compact support and $|x-y| \geq \rho_0$ outside $B_{2\rho_0}$.

Now we flatten the boundary by a $C^{1,1}$ change of variables. Let $X = \Psi(x)$, where $\Psi : B_{3 \rho_0} \rightarrow V \subset \Rn$ is a $C^{1,1}$ diffeomorphism, which maps $\partial \Omega$ onto $\{X_1 = 0 \}$, $\Omega \cap B_{3\rho_0}$ is mapped onto $\Rn_+ =\{ x\in \Rn: x_1 >0 \}$ and $\delta_0(x) = (X_1)_+$. Since we assume $\Omega$ to be $C^{1,1}$ such a diffeomorphism exists. Let $V_1$ and $V_2$ be the images of $B_{\rho_0}$ and $B_{2\rho_0}$ respectively. Denote the points of $V \times V$ by $(X,Y)$ and the functions $x$ and $y$ defined in $V$ by $x = \Psi^{-1}(X)$ and $y = \Psi^{-1}(Y)$. With these notations, we have,
$$x-y = D\Psi^{-1}(X) (X-Y)  + O(|X-Y|^2),$$
and therefore
\begin{equation}\label{P3 e1}
|x-y|^2 = (X-Y)^T A(X) (X-Y)  + O(|X-Y|^3),
\end{equation}
where
$$A(X) = (D\Psi^{-1}(X))^T D\Psi^{-1}(X)$$
is a symmetric matrix, uniformly positive definite in $V_2$. Hence, 
$$\int_{B_{2\rho_0}} \frac{ \ell^{1/2}(\delta_0(x))  -  \ell^{1/2}(\delta_0(y))}{|x-y|^n} \dy = \int_{V_2} \frac{ \ell^{1/2}(X_1)_+)  -  \ell^{1/2}(Y_1)_+}{|(X-Y)^T A(X) (X-Y)|^{n/2}}  g(X, Y) \dY,$$
where 
$$g(X, Y) = \left( \frac{(X-Y)^T A(X) (X-Y)}{|x-y|^2}\right)^{n/2} |\det D\Psi^{-1} (Y)| .$$
Observe that $g(X, X)$ is well defined in $V_1$ by \eqref{P3 e1} and equals $|\det D\Psi^{-1} (X)|$. Note that $g\in C^{0,1}(V_2 \times V_2)$, since $\Psi$ is $C^{1,1}$ and by \eqref{P3 e1}.

Now we are reduced to proving that 
$$\psi(X) := \int_{V_2} \frac{ \ell^{1/2}(X_1)_+)  -  \ell^{1/2}(Y_1)_+}{|(X-Y)^T A(X) (X-Y)|^{n/2}}  g(X, Y) \dY $$ 
is uniformly bounded in $V_1^+ =V_1 \cap \{X_1 >0\}$ as a function of $X$.
We write $\psi(X) = \psi_1(X) + \psi_2(X)$, where
$$\psi_1(X) = \int_{V_2} \frac{ \ell^{1/2}(X_1)_+)  -  \ell^{1/2}(Y_1)_+}{|(X-Y)^T A(X) (X-Y)|^{n/2}}  \left( g(X, Y) - g(X,X) \right) \dY, $$
and
$$ \psi_2(X) = g(X, X) \int_{V_2} \frac{ \ell^{1/2}(X_1)_+)  -  \ell^{1/2}(Y_1)_+}{|(X-Y)^T A(X) (X-Y)|^{n/2}}  \dY.$$
Since $g$ is Lipschitz, $\ell$ is bounded, and $A$ is uniformly positive definite in $V_2$, we have
$$|\psi_1(X)|\leq C\int_{V_2} \frac{\dY}{|X-Y|^{n-1}} \leq C.$$
Let $M= M(X) = D\Psi(X)$. Then by the change of variables $Y = X+MZ$ and letting $e' = e_1^T M$ we obtain
$$\psi_2(X) = \int_{\mathbb{V}_X} \frac{ \ell^{1/2}((X_1)_+)  -  \ell^{1/2}((X_1 + e' \cdot Z)_+)}{|Z|^n}  \dZ,$$
where $\mathbb{V}_X = M^{-1}(V_2 - X)$. Since $M$ and $M^{-1}$ are uniformly bounded, $\mathbb{V}_X \subset B_k$, for some $k$ large, for all $X\in V_1^+$.   Without any loss of generality we can assume $e'$ to be $e_1$. In the set $B_k \setminus B_{\rho_0/2}$ the integral is bounded, hence
$$|\psi_2(X)| \leq C + \int_{B_{\rho_0/2}} \frac{ \ell^{1/2}((X_1)_+)  -  \ell^{1/2}((X_1 + e_1 \cdot Z)_+)}{|Z|^n}  \dZ.$$
Since $(X_1)_+ = \delta_0(x) \leq \rho_0$,  by Lemma \ref{1D bound} this quantity is bounded, hence $\psi \in L^{\infty}(V_1^+)$, completing the proof.
\end{proof}

Now we give the proof of Proposition \ref{oscillation}.

\begin{proof}[Proof of Proposition \ref{oscillation}]
Without any loss of generality, we assume $K + \Vert u \Vert_{L^\infty(\Omega)}=1$, since we can replace $u$ by $\frac{u}{K + \Vert u \Vert_{L^\infty(\Omega)}}$. Let $\rho_0 >0$ be given by Remark \ref{rho_remark}. Fix $x_0 \in \partial \Omega$. We will prove that there exist constants $C_0 >0$, $\rho_1 \in (0, \rho_0^4) $ and $\alpha \in (0, \frac{1}{2})$ depending only on $\Omega$ and monotone sequences $\{M_k\}$ and $\{m_k\}$ such that for all $k \geq 0$, 
\begin{equation}\label{osc e1}
M_k - m_k = 4^{-\alpha k}, \quad -1 \leq m_k \leq m_{k+1} < M_{k+1} \leq M_k \leq 1,
\end{equation}
and
\begin{equation}\label{osc e2}
m_k \leq C_0^{-1} \frac{u}{\ell^{1/2}(\delta)} \leq M_k \text{ in } D_{R_k}= D_{R_k}(x_0), \quad \text{where } R_k = \rho_1^{4^k}.
\end{equation}
If there exists such sequences then \eqref{osc eq} holds for all $R \leq \rho_1$, with $C =4^{\alpha}C_0 |\log \rho_1|^{\alpha}$.
Then, by increasing the constant $C$ if necessary \eqref{osc eq} holds for every $R\leq \rho_0$.

Now, we construct $\{M_k\}$ and $\{m_k\}$ by induction. By Theorem \ref{bd-HSLS} there exists a constant $C_0$ depending on $\Omega$ such that $|u(x)| \leq \frac{C_0}{2} \ell^{1/2}(\delta(x))$ in $\Omega$, therefore we can find $M_0$ and $m_0$ such that \eqref{osc e1} and \eqref{osc e2} hold.

Now, assume that we have sequences till $M_k$ and ${m_k}$. Let 
$$u_k = C_0^{-1} u - m_k \ell^{1/2}(\delta_0).$$
We denote the positive and negative parts of $u_k$ by $u_k^+$ and $u_k^-$ respectively. Then $u_k = u_k^+ - u_k^-$. By the induction hypothesis,
$$u_k^+ = u_k \quad \text{and} \quad u_k^- = 0 \quad \text{in} \,\, B_{R_k}.$$
For any $j \leq k$, $C_0^{-1}u \geq m_j \ell^{1/2}(\delta)$  in $B_{R_j}$, therefore by definition,
$$u_k\geq (m_j - m_k)\ell^{1/2}(\delta_0) \geq (m_j - M_k +M_k - m_k) \ell^{1/2}(\delta_0) \geq (-4^{-\alpha j} + 4^{-\alpha k} ) \ell^{1/2}(\delta_0) \,\,\text{in} \,\, B_{R_j}.$$
Using $4^{-i} = \dfrac{\ell(R_i)}{\ell(\rho_1)}$ and $\delta_0 \leq R_j\,\text{ in} \,\, B_{R_j}$ we have,
\begin{align*}
u_k &\geq - \ell(\rho_1)^{-\alpha} \left[  \ell(R_j)^{\alpha} - \ell(R_k)^{\alpha}  \right] \ell^{1/2} (\delta_0)
\\
&\geq - \ell(\rho_1)^{-\alpha} \left[  \ell(R_j)^{\alpha} - \ell(R_k)^{\alpha}  \right] \ell^{1/2} (R_j)
\\
&=  - \ell(\rho_1)^{-\alpha}  \ell^{\frac{1}{2} +\alpha} (R_k) \left[   \left(\frac{\ell(R_j)}{\ell(R_k)} \right)^{\alpha + \frac{1}{2}} - \left(\frac{\ell(R_j)}{\ell(R_k)} \right)^{ \frac{1}{2}}  \right] 
\\
&=  - \ell(\rho_1)^{-\alpha}  \ell^{\frac{1}{2} +\alpha} (R_k)  \left(\frac{\ell(R_j)}{\ell(R_k)} \right)^{ \frac{1}{2}}\left[   \left(\frac{\ell(R_j)}{\ell(R_k)} \right)^{\alpha} - 1  \right] .
\end{align*} 
Since for every $x \in B_{R_0} \setminus B_{R_k}$ there is $j<k$ such that
$$|x-x_0| < R_j = \rho_1^{4^{j}} \leq |x-x_0|^{1/4},$$
we find
\begin{equation}\label{osc e3}
u_k \geq - \ell(\rho_1)^{-\alpha}  \ell^{\frac{1}{2} +\alpha} (R_k)  \left(\frac{4 \ell(|x-x_0|)}{\ell(R_k)} \right)^{ \frac{1}{2}}\left[   \left(\frac{4 \ell(|x-x_0|)}{\ell(R_k)} \right)^{\alpha} - 1  \right] \quad \text{outside} \quad B_{R_k}.
\end{equation}
By \eqref{osc e3}, at $x \in B_{R_k / 2}(x_0)$ we then have,
\begin{align*}
0 \leq -\Ld u_k^- (x) &= c_n \int_{x+y \not \in B_{R_k}}\frac{u_k^- (x+y)}{|y|^n}\dy
\\
&\leq c_n \ell(\rho_1)^{-\alpha} \int_{2 {\rm diam} \Omega \geq |y| \geq R_k/2} \ell(R_k)^{\alpha + \frac{1}{2}} \left(\frac{4 \ell(2|y|)}{\ell(R_k)} \right)^{ \frac{1}{2}}\left[   \left(\frac{4 \ell(2|y|)}{\ell(R_k)} \right)^{\alpha} - 1  \right]\frac{\dy}{|y|^n}
\\
&\leq c_n \ell(\rho_1)^{-\alpha} \ell(R_k)^{\alpha + \frac{1}{2}}\int_{\frac{2 {\rm diam} \Omega}{R_k} \geq |z| \geq 1/2}  \left(\frac{4 \ell(2|z|R_k)}{\ell(R_k)} \right)^{ \frac{1}{2}}\left[   \left(\frac{4 \ell(2|z|R_k)}{\ell(R_k)} \right)^{\alpha} - 1  \right]\frac{\dz}{|z|^n}
\\
&\leq C \ell(\rho_1)^{-\alpha} \ell(R_k)^{\alpha + \frac{1}{2}}\int_{1/2} ^{\frac{2 {\rm diam} \Omega}{R_k}} \left(\frac{4 \ell(2R_k r)}{\ell(R_k)} \right)^{ \frac{1}{2}}\left[   \left(\frac{4 \ell(2R_k r)}{\ell(R_k)} \right)^{\alpha} - 1  \right]\frac{\dr}{r}
\\
&\leq C \ell(\rho_1)^{-\alpha} \ell(R_k)^{\alpha + \frac{1}{2}}\int_{1/2} ^{\frac{0.01}{2R_k}} \left(\frac{4 }{1- \ell(R_k)\log 2r} \right)^{ \frac{1}{2}}\left[   \left(\frac{4 }{1- \ell(R_k)\log 2r} \right)^{\alpha} - 1  \right]\frac{\dr}{r}
\\
&\qquad  +C \ell(\rho_1)^{-\alpha} \int_{\frac{0.01}{2R_k}} ^{\frac{2 {\rm diam} \Omega}{R_k}}   \left(1- \ell(R_k)^\alpha \right) \frac{\dr}{r}
\\
&\leq C \ell(\rho_1)^{-\alpha} \ell(R_k)^{\alpha - \frac{1}{2}} \int_{\ell(R_k) \log 100}^{1}  \frac{4^{1/2}}{t^{1/2}} \left(\frac{4^\alpha}{t^\alpha} - 1 \right) \dt + C \ell(\rho_1)^{-\alpha}\left(C- \ell(R_k)^\alpha \right)
\\
&\leq C \ell(\rho_1)^{-\alpha} \ell(R_k)^{\alpha - \frac{1}{2}} \int_{1}^{\infty} (4t)^{1/2}((4t)^\alpha - 1 ) \frac{\dt}{t^2} + C \ell(\rho_1)^{-\alpha}
\\
& \leq \varepsilon_0(\alpha) \ell(\rho_1)^{-\alpha} \ell(R_k)^{\alpha - \frac{1}{2}} + C \ell(\rho_1)^{\frac{1}{2}-2\alpha} \ell(R_k)^{\alpha - \frac{1}{2}} ,
\end{align*}
where $\varepsilon_0(\alpha) = C \int_{1}^{\infty} (4t)^{1/2}((4t)^\alpha - 1 ) \frac{\dt}{t^2} \rightarrow 0$ as $\alpha \rightarrow 0$.

Then, writing $u_k^+ = C_0^{-1} u - m_k \ell^{1/2}(\delta_0) + u_k^{-}$ and using Lemma \ref{L prelim3} we have in $D_{R_k/2}$
\begin{align*}
|\Ld u_k^+| &\leq C_0^{-1} |\Ld u| + |m_k| |\Ld \ell^{1/2}(\delta_0)| +|\Ld u_k^-|
\\
&\leq (C_0^{-1} + C ) + \left(\varepsilon_0 + C\ell(\rho_1)^{\frac{1}{2} - \alpha} \right) \ell(\rho_1)^{-\alpha} \ell(R_k)^{\alpha - \frac{1}{2}}
\\
&\leq \left(C \ell(\rho_1)^{\frac{1}{2} - \alpha} + \left(\varepsilon_0 + C\ell(\rho_1)^{\frac{1}{2} - \alpha} \right) \ell(\rho_1)^{-\alpha} \right) \ell(R_k)^{\alpha- \frac{1}{2}}
\\
&= \left(C \ell(\rho_1)^{\frac{1}{2} - \alpha} + \varepsilon_1  \ell(\rho_1)^{-\alpha} \right) \ell(R_k)^{\alpha- \frac{1}{2}},
\end{align*}
where we denote $\varepsilon_1 = \varepsilon_0 + C\ell(\rho_1)^{\frac{1}{2} - \alpha} $.

Now we can apply lemmas \ref{L prelim1} and \ref{L prelim2} for $u_k^+$, recalling that $u_k^+ = u_k$ in $D_{R_k}$ to obtain
\begin{align}\label{osc e4}
\sup_{D_{\upkappa' R_k/2}^+} \left(C_0^{-1}\frac{u}{\ell^{1/2} (\delta)} - m_k \right) \leq C\left(  \inf_{D_{\upkappa' R_k/2}^+} \left(C_0^{-1}\frac{u}{\ell^{1/2} (\delta)} - m_k \right) + \left(C \ell(\rho_1)^{\frac{1}{2} - \alpha} + \varepsilon_1 \ell(\rho_1)^{-\alpha}\right) \ell(R_k)^{\alpha} \right) \nonumber
\\
\leq C\left(  \inf_{D_{ R_k/4}} \left(C_0^{-1}\frac{u}{\ell^{1/2} (\delta)} - m_k \right) + \left(C \ell(\rho_1)^{\frac{1}{2} - \alpha} + \varepsilon_1 \ell(\rho_1)^{-\alpha}\right) \ell(R_k)^{\alpha} \right).
\end{align}
We can repeat all the arguments with $u^k = M_k \ell^{1/2}(\delta_0)- C_0^{-1} u$ to obtain 
\begin{equation}\label{osc e5}
\sup_{D_{\upkappa' R_k/2}^+} \left(M_k - C_0^{-1}\frac{u}{\ell^{1/2} (\delta)} \right)\leq C\left(  \inf_{D_{ R_k/4}} \left(M_k - C_0^{-1}\frac{u}{\ell^{1/2} (\delta)}\right) + \left(C \ell(\rho_1)^{\frac{1}{2} - \alpha} + \varepsilon_1 \ell(\rho_1)^{-\alpha}\right) \ell(R_k)^{\alpha} \right).
\end{equation}
Adding \eqref{osc e4} and \eqref{osc e5} we have,
\begin{align*}
M_k - m_k &\leq C\Bigg(\inf_{D_{ R_k/4}} \left(C_0^{-1}\frac{u}{\ell^{1/2} (\delta)} - m_k \right) +  \inf_{D_{ R_k/4}} \left(M_k - C_0^{-1}\frac{u}{\ell^{1/2} (\delta)}\right)  
\\
&\qquad \qquad +  \left(C \ell(\rho_1)^{\frac{1}{2} - \alpha} + \varepsilon_1 \ell(\rho_1)^{-\alpha}\right) \ell(R_k)^{\alpha} \Bigg)
\\
&=  C\Bigg(\inf_{D_{ R_k/4}} C_0^{-1}\frac{u}{\ell^{1/2} (\delta)}  -  \sup_{D_{ R_k/4}}  C_0^{-1}\frac{u}{\ell^{1/2} (\delta)} 
\\
&\qquad \qquad + M_k- m_k  + \left(C \ell(\rho_1)^{\frac{1}{2} - \alpha} + \varepsilon_1 \ell(\rho_1)^{-\alpha}\right) \ell(R_k)^{\alpha} \Bigg).
\end{align*}
Substituting $M_k - m_k = 4^{-\alpha k}$ and $\ell(R_k) = 4^{-k}\ell(\rho_1)$, we have
$$\sup_{D_{ R_k/4}} C_0^{-1}\frac{u}{\ell^{1/2} (\delta)}  -  \inf_{D_{ R_k/4}}   C_0^{-1}\frac{u}{\ell^{1/2} (\delta)} \leq \left( \frac{C-1}{C} + C \ell(\rho_1)^{1/2} + \varepsilon_1(\alpha)  \right)4^{-\alpha k}.$$
Now we choose $\alpha$ and $\rho_1 \leq \min \{4^{-1/3}, \rho_0^4 \}$ small enough so that 
$$\frac{C-1}{C} + C \ell(\rho_1)^{1/2} + \varepsilon_0(\alpha) + C\ell(\rho_1)^{\frac{1}{2} - \alpha}   \leq 4^{-\alpha} \quad \text{and} \qquad R_{k+1}= R_k^4 \leq R_k/4. $$
This is possible since $C$ depends only on $\Omega$ and $\varepsilon_0 \rightarrow 0$ as $\alpha \rightarrow 0$. Then, we find
$$\sup_{D_{ R_{k+1}}} C_0^{-1}\frac{u}{\ell^{1/2} (\delta)}  -  \inf_{D_{ R_{k+1}}}   C_0^{-1}\frac{u}{\ell^{1/2} (\delta)} \leq 4^{-\alpha (k+1)},$$
and therefore we can choose $M_{k+1}$ and $m_{k+1}$ satisfying \eqref{osc e1} and\eqref{osc e2}, completing the proof by induction.
\end{proof}
Finally we give the proof of Theorem \ref{bd-reg}:
\begin{proof}[Proof of Theorem \ref{bd-reg}]
Define $v = \frac{u}{\ell^{1/2}(\delta)}$ in $\Omega$ and $K = \Vert f \Vert_{L^\infty(\Omega)}$. As in the proof of Proposition \ref{oscillation} we may assume $K + \Vert u \Vert_{L^\infty(\Omega)}=1$.By Theorem \ref{bd-HSLS} there exists a constant $C$ depending only on $\Omega$ such that,
\begin{equation}\label{one}
\Vert v \Vert_{L^\infty(\Omega)} \leq C.
\end{equation}
By Proposition \ref{oscillation} and \eqref{one} there exists $\tilde \alpha \in (0, 1/2)$ such that for all $x_0 \in \partial \Omega$ and $\rho \leq \rho_0$,
\begin{equation}\label{two}
\sup_{B_{\rho}(x_0) \cap \Omega} v - \inf_{B_{\rho}(x_0)\cap \Omega} v \leq C \ell(\rho)^{\tilde \alpha}.
\end{equation}
Let $x\in \Omega$, $R = \dist (x, \partial \Omega)$. 
By Lemma \ref{scaling lemma} $u_R(z):=u(Rz)$ satisfies $\Ld u_R = f(R\cdot) + 2  u_R \log R$ in $B_1(x)$.
Therefore, by \cite[Theorem 1.2]{BRSS26} , there exists $\beta \in (0,1)$ such that for any $y,z \in \bar B_{R/2}(x) $
$$|u(y) - u(z)| \leq C(K + 2|\log R| \Vert u \Vert_{L^{\infty}(\Omega)}) \ell(|y-z|/R)^{\beta} \ \leq \frac{C}{\ell(R)^{1+\beta}} \ell(|y-z|)^{\beta}, $$
where we use that $  \ell (|y-z|/R) \ell(R) \leq C \ell(|y-z|)$ which follows from \cite[Lemma 3.42]{CLS24}.
Since $|\frac\rmd{\dt} \ell^{-1/2}(t)| \leq \frac{C}{t}$ and $3R/2 \geq \delta \geq R/2$ in $B_{R/2}(x)$, we have
$$\Vert \ell^{-1/2}(\delta) \Vert_{L^\infty(B_{R/2}(x))} \leq C \ell^{-1/2} (R),$$
and
$$|\ell^{-1/2}(\delta(y)) - \ell^{-1/2}(\delta(z))| \leq C\frac{|y-z|}{R} \leq C\frac{\ell^{\beta}(|y-z|)}{\ell^\beta(R)} .$$
Using the above inequalities and \eqref{one} we have for any $y,z \in \bar B_{R/2}(x) $,
\begin{align}\label{three}
|v(y) - v(z)| &\leq \ell^{-1/2}(\delta(y))|u(y) - u(z) | + |u(z)||\ell^{-1/2}(\delta(y)) - \ell^{-1/2}(\delta(z))| \nonumber
\\
&\leq C \ell^{-1 - \beta - \frac{1}{2}}(R)\ell^{\beta}(|y-z|)+ C \ell^{-\beta }(R)\ell^{\beta}(|y-z|)\nonumber
\\
&\leq C \ell^{-\beta - \frac{3}{2}} (R)\ell^{\beta}(|y-z|).
\end{align}
Now, let $x,y \in \Omega$, $R = \dist (x, \partial \Omega) \geq \dist (y, \partial \Omega)$ and $r=|x-y|$. We show that $|v(x) - v(y)| \leq C \ell^\alpha (r)$ for some $\alpha \in (0, 1/2)$.

If $r \geq 1$ then it follows from \eqref{one}. Assume $r<1$ and fix any $p \geq 1$.

\emph{Case 1:} Assume $\ell(r) \geq \ell(R)^p/2$. Let $x_0 \in \partial \Omega$ such that $|x-x_0| = \dist(x, \partial \Omega)$ . Then $x,y \in B_{R+r} (x_0)$ using \eqref{two} and the definition of $R$ we deduce
$$
|v(x) - v(y)| \leq C \ell(R+r)^{\tilde \alpha}  \leq C \ell^{\tilde\alpha/p} (r).
$$

\emph{Case 2:} Assume $\ell(r) < \ell(R)^p/2$. Since $p \geq 1$, we have $\ell(r)  < \ell(R) /2$, and hence $y \in B_{R^2}(x) \subset B_{R/2}(x) $. Then using \eqref{three} we obtain
$$|v(x) - v(y)| \leq C \ell^{-\beta - \frac{3}{2}} (R)\ell^{\beta}(r) \leq C \ell^{\beta - \frac{\beta + 3/2}{p}}(r).$$
Now we fix $p = \frac{3+2\beta}{\beta}$ to get $$|v(x) - v(y)|\leq C \ell^{ \frac{\beta}{2} }(r).$$
Now we take $\alpha = \min \{  \frac{\tilde \alpha}{p}, \frac{\beta}{2} \} \in (0, 1/2)$ to finish the proof.
\end{proof}

\section{Behaviour of $\Ld u$ outside $\partial \Omega$}
Throughout this section and the next, by a solution we mean a classical solution unless otherwise mentioned. As mentioned in Remark \ref{rho_remark}, $\rho_0$ is assumed to be small.
%
%
We prove two technical lemmas before proceeding to the main result of this section. 
\begin{lem}\label{int formula}
Let $r>0$, $z \in \Rn$ and $|z| \neq r$. Then
\begin{itemize}
\item[(a)] If $|z| <r$ then $$\int_{\partial B_r} \frac{\rmd \sigma(x)}{|z-x|^n} =\frac{|S^{n-1}|r}{r^2 - |z|^2}.$$
\item[(b)] If $|z| >r$ then $$\int_{\partial B_r} \frac{\rmd \sigma(x)}{|z-x|^n} =\frac{|S^{n-1}|r^{n-1}}{|z|^n - r^2 |z|^{n-2}}.$$
\end{itemize}
\end{lem}
\begin{proof}
If $|z| < r$, the proof directly follows from \cite[(2.26)]{GT} by choosing $u\equiv 1$ which is harmonic.

Let $|z| >r$. Define the Kelvin transform of $z$, $z^* := \frac{r^2 z}{|z|^2}$. If $x \in \partial B_{r}$, $|x| = r = |x^*|$. By \cite[Proposition A.3(e)]{Buc16}, 
$$|z^* - x| = \frac{r}{|z|}|z-x|.$$
Since $|z^*| <r$, by (a) 
\begin{align*}
\int_{\partial B_r} \frac{\rmd \sigma(x)}{|z-x|^n} &= \left( \frac{r}{|z|} \right)^n  \int_{\partial B_r} \frac{\rmd \sigma(x)}{|z^*-x|^n}
\\
&=\left( \frac{r}{|z|} \right)^n  \frac{|S^{n-1}|r}{r^2 - |z^*|^2}
\\
&= \frac{|S^{n-1}|r^{n-1}}{|z|^n - r^2 |z|^{n-2}},
\end{align*}
hence, completing the proof of (b).
\end{proof}

\begin{lem}\label{bd lemma}
There exists a constant $C>0$ such that for all $x \in \Rn \setminus \bar\Omega$ such that $\delta(x) <\frac{\rho_0}{2}$ the following holds
$$\left| c_n\int_{\Omega}\frac{\ell(\delta(y))^{1/2} }{|x-y|^{n}}\dy-2\ell(\delta(x))^{-1/2} \right|\leq C.$$
\end{lem}

\begin{proof}
We will show the upper and lower bound for $c_n\int_{\Omega}\frac{\ell(\delta(y))^{1/2} }{|x-y|^{n}}\dy$ separately. That is, we will show that there exists a constant $C>0$ such that 
\begin{equation*}
2\ell(\delta(x))^{-1/2} -C\leq c_n\int_{\Omega}\frac{\ell(\delta(y))^{1/2} }{|x-y|^{n}}\dy \leq 2\ell(\delta(x))^{-1/2} +  C.
\end{equation*}
Since $\Omega$ is $C^{1,1}$ it satisfies uniform exterior ball condition, therefore there exists $x_1 \in \Rn$ such that $B_{\rho_0}(x_1) \subset \Rn\setminus \Omega$, $\bar B_{\rho_0}(x_1) \cap \bar\Omega= \{ x_0 \}$ and $|x-x_1| = \rho_0 - \delta(x)$. For $y\in \Omega$, $\delta(y) \leq {\rm dist} (y, B_{\rho_0}(x_1)) = |y-x_1| - \rho_0$.
By monotonicity of $\ell$,
\begin{align}\label{boundary e1}
c_n\int_{\Omega}\frac{\ell(\delta(y))^{1/2} }{|x-y|^{n}}\dy &\leq c_n\int \limits_{B_{\rho_{0} + {\rm diam} \Omega}(x_1) \setminus B_{\rho_0}(x_1)}\frac{\ell(|y - x_1| - \rho_0)^{1/2} }{|x-y|^{n}}\dy \nonumber
\\
&=\int_{0}^{ {\rm diam} \Omega} \ell(t)^{1/2} \left[c_n \int_{\partial B_{\rho_0 +t}(x_1)} \frac{\rmd \sigma(y)}{|x-y|^n} \right] \dt,
\end{align}
where we have substituted $t = |y-x_1|-\rho_0$. Using Lemma \ref{int formula}(a) the inner integral becomes
\begin{align*}
c_n \int_{\partial B_{\rho_0 +t}(x_1)} \frac{\rmd \sigma(y)}{|x-y|^n} 
&= \frac{c_n |S^{n-1}|(\rho_0+t)}{(\rho_0+t)^2 - |x-x_1|^2}
\\
&\leq \frac{2(\rho_0+t)}{(\rho_0+t)^2 - (\rho_0 - \delta(x))^2}
\\
&= \frac{1}{t+\delta(x)} + \frac{1}{t-\delta(x)+2\rho_0}
\\
&\leq \frac{1}{t+\delta(x)} + \frac{1}{\rho_0},
\end{align*}
where in the last line we have used $t =|y-x_1| - \rho_0 \geq \delta(x) - \rho_0$. Substituting this estimate in \eqref{boundary e1} we have,
\begin{align}\label{UB}
c_n \int_{B_{\rho_0 +t}(x_1)} \frac{\rmd \sigma(y)}{|x-y|^n} &\leq
\int_{0}^{ {\rm diam} \Omega} \ell(t)^{1/2} \left[\frac{1}{t+\delta(x)} + \frac{1}{\rho_0} \right] \dt \nonumber
\\
&\leq \int_0^{\delta(x)}\frac{\ell(t)^{1/2}}{t+\delta(x)} \dt +\int_{\delta(x)}^{{\rm diam} \Omega} \frac{\ell(t)^{1/2}}{t+\delta(x)} \dt +\frac{{\rm diam} \Omega}{\rho_0} \nonumber
\\
&\leq \int_0^{\delta(x)}\frac{1}{t+\delta(x)} \dt +\int_{\delta(x)}^{{\rm diam} \Omega} \frac{\left|\log \frac{1}{t}\right|^{-1/2}}{t} \dt +\frac{{\rm diam} \Omega}{\rho_0} \nonumber
\\
&\leq \log 2 + 2\left( \log \frac{1}{\delta(x)} \right)^{1/2}+ C \nonumber
\\
&\leq 2 \ell(\delta(x))^{-1/2} + C,
\end{align}
where we have used $\ell \leq 1$ in the second line.

Since $\Omega$ is $C^{1,1}$ it also satisfies uniform interior ball condition, therefore there exists $x_2 \in \Rn$ such that $B_{\rho_0}(x_2) \subset \Omega$, $\bar B_{\rho_0}(x_2) \cap \partial\Omega= \{ x_0 \}$ and $|x-x_2| = \rho_0 + \delta(x)$. For $y\in B_{\rho_0}(x_2)$, $\delta(y) \geq {\rm dist} (y, \partial B_{\rho_0}(x_2)) = \rho_0 - |y-x_2|$.
By monotonicity of $\ell$,
\begin{align}\label{boundary e2}
c_n\int_{\Omega}\frac{\ell(\delta(y))^{1/2} }{|x-y|^{n}}\dy &\geq c_n\int \limits_{ B_{\rho_0}(x_2)}\frac{\ell(\rho_0 - |y-x_2|)^{1/2} }{|x-y|^{n}}\dy \nonumber
\\
&\geq\int_{\delta(x)}^{ \rho_0} \ell(t)^{1/2} \left[c_n \int_{\partial B_{\rho_0 -t}(x_2)} \frac{\rmd \sigma(y)}{|x-y|^n} \right] \dt,
\end{align}
where we have substituted $t = \rho_0 - |y-x_2|$. Using Lemma \ref{int formula}(b) the inner integral becomes
\begin{align*}
c_n \int_{\partial B_{\rho_0 - t}(x_2)} \frac{\rmd \sigma(y)}{|x-y|^n} 
&= \frac{c_n |S^{n-1}|(\rho_0-t)^{n-1}}{  |x-x_2|^n - (\rho_0-t)^2 |x-x_2|^{n-2} }
\\
&= \frac{2(\rho_0-t)^{n-1}}{  (\rho_0 + \delta(x) )^{n-2}[(\rho_0 + \delta(x) )^2 - (\rho_0-t)^2 ] }
\\
&= \left(\frac{\rho_0-t}{\rho_0 + \delta(x)} \right)^{n-2}\frac{2(\rho_0 - t)}{(2\rho_0 +\delta(x) - t)(\delta(x) +t)}
\\
&= \frac{1}{\delta(x)+t}\left(1- \frac{t+\delta(x)}{\rho_0 + \delta(x)} \right)^{n-2}\left(1- \frac{\delta(x) + t}{2\rho_0 +\delta(x) - t} \right)
\\
&\geq \frac{1}{\delta(x)+t}\left(1- \frac{t+\delta(x)}{\rho_0 + \delta(x)} \right)^{n-1}
\\
&\geq \frac{1}{\delta(x)+t} - \frac{n-1}{\rho_0+\delta(x)}
\\
&\geq \frac{1}{t} - \frac{\delta(x)}{t^2} - \frac{n-1}{\rho_0},
\end{align*}
where we have used that $t\leq \rho_0$ in the third last line and the inequality $(1-X)^n \geq 1-nX$ for $X = \frac{t+\delta(x)}{\rho_0 + \delta(x)} \in [0,1]$ in the second last line. Substituting this estimate in \eqref{boundary e2} we have,
\begin{align}\label{LB}
c_n\int_{\Omega}\frac{\ell(\delta(y))^{1/2} }{|x-y|^{n}}\dy &\geq \int_{\delta(x)}^{ \rho_0} \ell(t)^{1/2} \left[\frac{1}{t} - \frac{\delta(x)}{t^2} - \frac{n-1}{\rho_0} \right] \dt \nonumber
\\
&\geq \int_{\delta(x)}^{ \rho_0}  \frac{\ell(t)^{1/2}}{t}  \dt - C \nonumber
\\
&\geq 2 \ell(\delta(x))^{-1/2} - C,
\end{align}
where we have used $\ell \leq 1$ in the second line. The result follows by combining \eqref{UB} and \eqref{LB}.
\end{proof}

Recall that $v$ is the function $\frac{u}{\ell(\delta)^{1/2}}$ in $\Omega$ extended continuously to $\bar \Omega$, and $v\in \mathcal{L}^{\alpha}(\bar \Omega)$ for some $\alpha \in (0, \frac{1}{2})$. Now we prove the main result of this section which studies the behaviour of $\Ld u$ outside $\partial \Omega$.
\begin{prop}\label{bd estimate}
Let $u$ be a solution to \eqref{e1-semilin}, $x \in \Rn \setminus \bar\Omega$ and $x_0 \in \partial \Omega$ such that $\delta(x) = |x-x_0|<\frac{\rho_0}{2}$. Then there exists a constant $C>0$ depending on $n, \Omega$ and $\Vert v \Vert_{\mathcal{L}^\alpha(\bar\Omega)}$ such that
\begin{enumerate}
\item[(a)]$|\Ld u(x) +2v(x_0) \ell(\delta(x))^{-1/2}| \leq C \ell(\delta(x))^{\alpha-1/2}$.
\item[(b)] $|\Ld u(x) | \leq C \ell(\delta(x))^{-1/2}$.
\end{enumerate}
\end{prop}
\begin{proof}
For $x \in \Omega^c$, since $u\equiv 0$ in $\Omega^c$ we have,
\begin{align*}
\Ld u(x) &= - c_n \int_{\Omega}\frac{u(y)}{|x-y|^{n}}\dy
\\
&= - c_n \int_{\Omega}\frac{ v(y)\ell(\delta(y))^{1/2} }{|x-y|^{n}}\dy
\\
&= - c_n \int_{\Omega}\frac{ ( v(y)- v(x_0) )\ell(\delta(y))^{1/2} }{|x-y|^{n}}\dy - c_n v(x_0) \int_{\Omega}\frac{\ell(\delta(y))^{1/2} }{|x-y|^{n}}\dy.
\end{align*}
Therefore,
\begin{align*}
\left| \Ld u(x) + c_n v(x_0)\int_{\Omega}\frac{\ell(\delta(y))^{1/2} }{|x-y|^{n}}\dy \right| &\leq c_n \int_{\Omega}\frac{\left| ( v(y)- v(x_0) )\ell(\delta(y))^{1/2} \right| }{|x-y|^{n}}\dy \nonumber
\\
&\leq C\int_{\Omega}\frac{\left| \ell(|y-x_0|)^{\alpha}\ell(\delta(y))^{1/2} \right| }{|x-y|^{n}}\dy \nonumber
\\
&\leq C\int_{\Omega}\frac{ \ell(2|x-y|)^{\frac{1}{2}+\alpha}  }{|x-y|^{n}}\dy \nonumber
\\
&\leq C\int_{\delta(x)}^{\delta(x)+ \rm{diam}\Omega} \frac{\ell(2r)^{\alpha+\frac{1}{2}}}{r} \dr \nonumber
\\
&\leq C\int_{2\delta(x)}^{0.1} \frac{\dr}{r(\log 1/r)^{\alpha+\frac{1}{2}}} + C \nonumber
\\
&\leq C\ell(\delta(x))^{\alpha- \frac{1}{2}}
\end{align*}
where we have used that $\delta(y) \leq |y-x_0| \leq 2|x-y|$ in the third line and $\ell(\delta(x))^{\alpha- \frac{1}{2}} \geq C$ since $\alpha<1/2$ in the last line.

 By Lemma \ref{bd lemma} and $\alpha< 1/2$ we have,
\begin{align*}
|\Ld u(x) +2v(x_0) \ell(\delta(x))^{-1/2}| &\leq \left|\Ld u(x) +v(x_0) c_n\int_{\Omega}\frac{\ell(\delta(y))^{1/2} }{|x-y|^{n}}\dy\right| 
\\
&\qquad+ \Vert v \Vert_{L^\infty(\bar\Omega)}\left| c_n\int_{\Omega}\frac{\ell(\delta(y))^{1/2} }{|x-y|^{n}}\dy-2\ell(\delta(x))^{-1/2} \right|
\\
&\leq C\ell(\delta(x))^{\alpha- \frac{1}{2}} + C
\\
&\leq C\ell(\delta(x))^{\alpha- \frac{1}{2}},
\end{align*}
completing the proof of (a). (b) follows from (a) by triangle inequality and $\ell(\delta(x))^{\alpha- \frac{1}{2}} \leq \ell(\delta(x))^{- \frac{1}{2}}$.
\end{proof}
\section{Pohozaev identity in strictly star shaped domain}
Throughout this section, unless otherwise mentioned, any domain which is strictly star shaped, is strictly star shaped with respect to the origin.
\begin{lem}\label{energy bound}
Let $u$ be a solution to \eqref{e1-semilin}, where $\Omega$ is a star shaped domain with respect to the origin and $f$ is locally Lipschitz or $f(t)=\sigma t \log|t|$, $\sigma>0$. Let $\lambda \in (1, 3/2)$, $w=u_\lambda - u$ and $\mathcal{E}$ be the energy functional as defined in \eqref{energyfunc}. Then 
$$\mathcal E(w,w) \leq C[(\lambda-1) +\Vert w \Vert^2_{L^2(\Omega)}],$$
where $C$ is a constant depending on $\Omega, n, f, u$ but not on $\lambda$.
\end{lem}
\begin{proof} Since $\supp w \subset \bar\Omega$, we have
\begin{align} \label{energy e1}
\mathcal{E} (w,w)& = \mathcal{E}_L(w,w) + c_n
\iint_{\stackrel{x,y \in \R^n}{\text{\tiny $|x-y|\!\geq\! 1$}}} \frac{w(x)w(y)}{|x-y|^n} \dx \dy - \varrho_n \int_{\Rn}  w(x)^2 \,\dx \nonumber
\\
&\leq \mathcal{E}_L(w,w) + c_n \Vert w \Vert^2_{L^1(\Omega)} -\varrho_n \Vert w \Vert^2_{L^2(\Omega)} \nonumber
\\
&\leq \mathcal{E}_L(w,w) + c_n |\Omega| \Vert w \Vert^2_{L^2(\Omega)} -\varrho_n \Vert w \Vert^2_{L^2(\Omega)} \nonumber
\\
&\leq \mathcal{E}_L(w,w) + C \Vert w \Vert^2_{L^2(\Omega)},
\end{align}
where in the third line we use H\"older's inequality and the fact that $|x-y|\geq 1$ in the second term. $C>0$ is a constant depending on $\Omega, n$. 
If $f(t)=\sigma t \log|t|$, $\sigma>0$ then there exists a constant $c>0$ such that 
$$f(a) - f(b) \leq c(a-b) \quad \text{for all} \quad a,b\in u(\Rn), a \geq b$$
Using bilinearity  of $\mathcal{E}_L$,
\begin{align*}
\mathcal{E}_L(w,w) &= \mathcal{E}_L(u_\lambda,u_\lambda) - \mathcal{E}_L(u,u)+ 2\mathcal{E}_L(u,u-u_\lambda)
\\
&= \lambda^{-n} \mathcal{E}_L(u,u) + 2 \lambda^{-n} \log \lambda\int_{\Rn} u(x)^2 \dx -\mathcal{E}_L(u,u)  +2 \int_{\Rn}(u(x)-u_\lambda(x)) f(u(x))\dx
\\
&\leq (\lambda^{-n} - 1) \mathcal{E}_L(u,u) + C(u)(\lambda-1) + 2 \int_{\Omega} [ F(u(x)) - F(u_\lambda(x)) + C |u_\lambda(x) - u(x)|^2]\dx
\\
&\leq C(u)(\lambda-1) +2(1- \lambda^{-n} )\int_{\Omega} F(u(x))\dx  +C \int_{\Omega} |w(x)|^2 \dx
\\
&\leq C(\lambda -1) + C\Vert w \Vert^2_{L^2(\Omega)},
\end{align*}
where $C>0$ is a constant depending on $u$ and $f$, if $f$ is locally Lipschitz, or $u$ and $c$, if $f(t)=\sigma t \log|t|$.  Combining this estimate with \eqref{energy e1} the result follows.
\end{proof}

\begin{lem}\label{L2 bound}
Let $u$ be a solution to \eqref{e1-semilin}, where $\Omega$ is a star shaped domain with respect to the origin and $f$ is locally Lipschitz or $f(t)=\sigma t \log|t|$, $\sigma>0$. Then 
$$\lim_{\lambda \rightarrow 1^+} \dfrac{\int_{\Rn} ( u(\lambda x) - u(x) )^2 \dx}{\lambda - 1} = 0.$$
\end{lem}
\begin{proof}
Define $w(x) := u(\lambda x) - u(x)$.  Since $w \equiv 0$ in $\Omega^c$, it is enough to show that for $\lambda>1$,
 $$\lim_{\lambda \rightarrow 1^+} \frac{ \Vert w \Vert_{L^2(\Omega)}^2}{\lambda-1} = 0.$$
Suppose $\eta_\varepsilon$, $\varepsilon < \frac{1}{2}$, be the standard (scaled) mollifier. Then,
\begin{equation}\label{L2 e0}
\Vert w \Vert_{L^2(\Omega)}^2 \leq 2 \Vert w - \eta_\varepsilon * w \Vert_{L^2(\Omega)}^2 + 2 \Vert \eta_\varepsilon * w \Vert_{L^2(\Omega)}^2.
\end{equation}
We first estimate $\Vert w - \eta_\varepsilon * w \Vert_{L^2(\Omega)}$. 
\begin{align}\label{L2 eq1}
\Vert w - \eta_\varepsilon * w \Vert_{L^2(\Omega)}
&= \left ( \int_{\Rn} \left( \int_{B_\varepsilon} \eta_{\varepsilon}(y) \left( w(x) - w(x-y) \right) \dy \right)^2 \dx \right)^{1/2} \nonumber
\\
&\leq \int_{B_\varepsilon} \left( \int_{\Rn} (w(x) - w(x-y))^2 \dx \right)^{1/2} \eta_\varepsilon (y) \dy \nonumber
\\
&\leq \left[ \sup_{y \in B_\varepsilon} \int_{\Rn} (w(x) - w(x-y))^2 \dx \right]^{1/2} \nonumber
\\
&\leq \left[ \sup_{y \in B_{ \tilde \varepsilon}} \int_{\Rn} (w(x) - w(x+y))^2 \dx \right]^{1/2},
\end{align}
for any $\tilde \varepsilon \in [ \varepsilon, \frac{1}{2}]$, where we have used Minkowski's integral inequality in the second line. For any $y, h \in B_{\tilde \varepsilon}$ we have,
\begin{align*}
\int_{\Rn} (w(x) - w(x+y))^2 \dx & \leq 2\int_{\Rn} (w(x) - w(x+h))^2 \dx + 2 \int_{\Rn}(w(x+h) - w(x+y))^2 \dx
\\
&= 2\int_{\Rn} (w(x) - w(x+h))^2 \dx + 2 \int_{\Rn}(w(x) - w(x+y-h))^2 \dx
\end{align*}
Averaging over $B_{\tilde \varepsilon}$ we obtain
\begin{align*}
\int_{\Rn} (w(x) - w(x+y))^2 \dx &\leq \dfrac{2}{|B_{\tilde \varepsilon}|} \int_{B_{ \tilde\varepsilon}} \int_{\Rn} (w(x) - w(x+h))^2 \dx\, \rm d h
\\
&\qquad +\dfrac{2}{|B_{\tilde \varepsilon}|} \int_{B_{ \tilde\varepsilon}} \int_{\Rn}(w(x) - w(x+y-h))^2 \dx\, \rm d h
\\
&\leq \dfrac{4}{|B_{\tilde \varepsilon}|} \int_{B_{2 \tilde\varepsilon}} \int_{\Rn} (w(x) - w(x+h))^2 \dx\, \rm d h.
\end{align*}
From \eqref{L2 eq1} we get,
$$\Vert w - \eta_\varepsilon * w \Vert_{L^2(\Omega)}^2 \leq \dfrac{4}{|B_{\tilde \varepsilon}|} \int_{B_{2 \tilde\varepsilon}} \int_{\Rn} (w(x) - w(x+h))^2 \dx\, \rm d h.$$
Multiplying both sides by $\frac{1}{\tilde \varepsilon}$ and integrating with respect to $\tilde \varepsilon$ from $\varepsilon$ to $\frac{1}{2}$ we obtain,
\begin{align}\label{L2 e2}
 \Vert w - \eta_\varepsilon * w \Vert_{L^2(\Omega)}^2 \log\frac{1}{2\varepsilon} &\leq \dfrac{4}{|B_{1}|} \int_{\varepsilon}^{\frac{1}{2}}\frac{1}{\tilde \varepsilon^{n+1}} \int_{B_{2 \tilde\varepsilon}} \int_{\Rn} (w(x) - w(x+h))^2 \dx \, {\rm d h} \, {\rm d \tilde\varepsilon} \nonumber
\\
&\leq \dfrac{4}{|B_{1}|} \int_{\varepsilon}^{\frac{1}{2}}\frac{1}{\tilde \varepsilon^{n+1}} \left(\int_{B_{1}} \mathbbm{1}_{|h| \leq 2\tilde \varepsilon}(h) \left( \int_{\Rn} (w(x) - w(x+h))^2 \dx\right) \rm d h\right) \rm d \tilde\varepsilon \nonumber
\\
&\leq \dfrac{4}{|B_{1}|} \int_{B_{1}}  \left(\int_{\varepsilon}^{\frac{1}{2}} \frac{\mathbbm{1}_{|h| \leq 2\tilde \varepsilon}(h)}{\tilde \varepsilon^{n+1}} {\rm d \tilde\varepsilon}
 \left( \int_{\Rn} (w(x) - w(x+h))^2 \dx\right) \right) {\rm d h} \nonumber
 \\ 
&\leq \dfrac{4}{|B_{1}|} \int_{B_{1}}  \left(\int_{|h|/2}^{\infty} \frac{\rm d t}{t^{n+1}} 
 \left( \int_{\Rn} (w(x) - w(x+h))^2 \dx\right) \right) {\rm d h}\nonumber
\\ 
&\leq \dfrac{4\times 2^n}{n|B_{1}|}
\int_{B_{1}}  \int_{\Rn} \frac{(w(x) - w(x+h))^2}{|h|^n} \dx \, {\rm d h} \nonumber
\\
&\leq C(n) \mathcal{E}(w,w).
\end{align}
Now we estimate $\Vert \eta_\varepsilon * w \Vert_{L^2(\Omega)}$. 
\begin{align*}
\Vert \eta_\varepsilon * w \Vert_{L^2(\Omega)}&= \Vert \eta_\varepsilon * u_\lambda - \eta_\varepsilon * u  \Vert_{L^2(\Omega)}
\\
&= \Vert \eta_{\lambda \varepsilon} * u ( \lambda \cdot) - \eta_\varepsilon * u(\cdot)  \Vert_{L^2(\Omega)}
\\
&\leq \Vert \eta_{\lambda \varepsilon} * u ( \lambda \cdot) - \eta_{\lambda\varepsilon} * u(\cdot)  \Vert_{L^2(\Omega)} + \Vert \eta_{\lambda \varepsilon} * u (  \cdot) - \eta_\varepsilon * u(\cdot)  \Vert_{L^2(\Omega)}
\\
&:= I_1 + I_2.
\end{align*}

\begin{align*}
I_1 &= \Vert \eta_{\lambda \varepsilon} * u ( \lambda \cdot) - \eta_{\lambda\varepsilon} * u(\cdot)  \Vert_{L^2(\Omega)}
\\
& = \left( \int_{\Rn} \left(\eta_{\lambda \varepsilon} * u ( \lambda x) - \eta_{\lambda\varepsilon} * u(x)\right)^2 \dx \right)^{1/2}
\\
& = \left( \int_{\Rn} \left( \int_1^\lambda \langle\nabla\eta_{\lambda \varepsilon} * u ( t x), x\rangle \dt\right)^2 \dx \right)^{1/2}
\\
&\leq \left( \int_1^\lambda\left( \int_{\Rn}  \langle\nabla\eta_{\lambda \varepsilon} * u ( t x), x\rangle^2 \dx\right)^{1/2} \dt \right)
\\
&\leq \sup_{x\in \Omega} |x| \left( \int_1^\lambda\left( \int_{\Rn}  |\nabla\eta_{\lambda \varepsilon} * u ( y)|^2 \dy\right)^{1/2} \frac{\dt}{t^{(n+2)/2}} \right)
\\
&\leq C(\Omega) \left( \int_1^\lambda\left( \int_{\Rn}  |\nabla\eta_{\lambda \varepsilon}( y)| \dy\right) \times \left( \int_{\Rn}  |u( y)|^2 \dy\right)^{1/2} \frac{\dt}{t^{(n+2)/2}} \right)
\\
&\leq C(\Omega, u) \left( \int_{\Rn}  \frac{1}{(\lambda \varepsilon)^{n+1}}|\nabla\eta(\frac{y}{\lambda \varepsilon})| \dy\right)  \left( \int_1^\lambda\frac{\dt}{t^{(n+2)/2}} \right)
\\
&\leq \frac{C(\Omega, u)}{\lambda \varepsilon} \left( \int_{\Rn}  |\nabla\eta(x)| \dx\right)  \left( \int_1^\lambda\dt \right)
\\
&\leq C(\Omega, u, \eta)\frac{(\lambda-1)}{\lambda \varepsilon}
\\
&\leq C\frac{\lambda-1}{\varepsilon},
\end{align*}
where we have used Minkowski's integral inequality in the fourth line and Young's convolution inequality in the sixth.
\begin{align*}
I_2 &= \Vert \eta_{\lambda \varepsilon} * u (  \cdot) - \eta_\varepsilon * u(\cdot)  \Vert_{L^2(\Omega)}
\\
&\leq \Vert \eta_{\lambda \varepsilon}  - \eta_\varepsilon \Vert_{L^1(\Omega)} \times \Vert  u   \Vert_{L^2(\Omega)}
\\
&\leq C(u) \int_{\Rn}\left\vert  \int_{\varepsilon}^{\lambda\varepsilon} \frac{\partial}{\partial t} \eta_t (x) \dt  \right\vert \dx
\\
&\leq C(u) \int_{\varepsilon}^{\lambda\varepsilon} \int_{\Rn}\left\vert   \frac{\partial}{\partial t} \eta_t (x)  \right\vert \dx \dt
\\
&= C(u) \int_{\varepsilon}^{\lambda\varepsilon} \int_{\Rn}\left\vert   -\frac{n}{t^{n+1}} \eta(\frac{x}{t}) - \frac{x}{t^{n+2}}\cdot\nabla\eta(\frac{x}{t})  \right\vert \dx \dt 
\\
&= C(u) \int_{\varepsilon}^{\lambda\varepsilon} \int_{\Rn}\left\vert   n \eta(x) + x \cdot \nabla \eta(x)  \right\vert \dx \, \frac{\dt}{t} 
\\
&\leq C(u, n, \Omega) \log \lambda
\\
&\leq C (\lambda-1) ,
\end{align*}
where we have used Young's convolution inequality in the second line and Tonelli's theorem in the fourth. Therefore,
\begin{equation}\label{L2 e3}
\Vert \eta_\varepsilon * w \Vert_{L^2(\Omega)} \leq C\frac{\lambda-1}{\varepsilon}  + C (\lambda-1) .
\end{equation}
By \eqref{L2 e0}, \eqref{L2 e2}, and \eqref{L2 e3} we have
$$
\Vert w \Vert_{L^2(\Omega)}^2 \leq C  \left[ \frac{\mathcal{E} (w,w) }{\log\frac{1}{2\varepsilon}} + \frac{(\lambda-1)^2}{\varepsilon^2}  +  (\lambda-1)^2  \right],
$$
where $C$ is a constant independent of $\lambda$. Now fixing $\varepsilon= (\lambda - 1)^{1/4}$ and by Lemma \ref{energy bound} we have
$$
\Vert w \Vert_{L^2(\Omega)}^2 \leq C  \left[ \frac{(\lambda-1) + \Vert w \Vert_{L^2(\Omega)}^2 }{\log\frac{1}{2(\lambda-1)^{1/4}}} + (\lambda-1)^{3/2}  +  (\lambda-1)^2  \right].
$$
For $\lambda$ close to $1$ we have $\frac{C}{\log\frac{1}{2(\lambda-1)^{1/4}}}<\frac{1}{2}$, implying
$$
\Vert w \Vert_{L^2(\Omega)}^2 \leq C  \left[ \frac{(\lambda-1)  }{\log\frac{1}{2(\lambda-1)^{1/4}}} + (\lambda-1)^{3/2}  +  (\lambda-1)^2  \right].
$$
Then it follows that $\lim_{\lambda \rightarrow 1^+} \frac{ \Vert w \Vert_{L^2(\Omega)}^2}{\lambda-1} = 0$, completing the proof.
\end{proof}

\begin{lem}\label{poh bd final}
Let $\Omega$ be a bounded $C^{1,1}$ domain strictly star shaped with respect to the origin, $u$ be a solution to \eqref{e1-semilin} and $f$ be locally Lipschitz, define
$$I_\lambda = \int_{\Rn} u_\lambda(x) \Ld u_{1/\lambda} (x) \dx.$$
Then
$$\frac{d}{d \lambda} \Big|_{\lambda = 1^+} I_{\lambda}= -2\int_{\partial \Omega} (x \cdot \nu) (v(x))^2 \rmd\sigma(x).$$
\end{lem}
\begin{proof}
By Lemma \ref{scaling lemma} and symmetry we get
\begin{align*}
I_\lambda &= \frac{1}{2} \left( \int_{\Rn} u_\lambda(x) \Ld u_{1/\lambda} (x) \dx + \int_{\Rn} u_{1/\lambda} (x) \Ld u_\lambda(x) \dx \right)
\\
&= \frac{1}{2} \left( \int_{\Rn} u(\lambda x) \Ld u (x/\lambda) \dx + \int_{\Rn} u (x/ \lambda) \Ld u(\lambda x) \dx \right)  
\\
&= \frac{1}{2} \left( \int_{\Omega/ \lambda} u(\lambda x) f( u (x/\lambda)) \dx + \int_{\Omega/ \lambda} u (x/ \lambda) f( u(\lambda x) ) \dx + \int_{\lambda \Omega \setminus  \Omega/ \lambda} u (x/ \lambda) \Ld u(\lambda x) \dx \right) 
\\
&= \frac{1}{2} \left( \int_{\Rn} u(\lambda x) f( u (x/\lambda)) \dx + \int_{\Rn} u (x/ \lambda) f( u(\lambda x) ) \dx\right)
\\
&\qquad - \frac{1}{2}\int_{\lambda \Omega \setminus  \Omega/ \lambda} u (x/ \lambda) f( u(\lambda x) ) \dx + \frac{1}{2}\int_{\lambda \Omega \setminus  \Omega/ \lambda} u (x/ \lambda) \Ld u(\lambda x) \dx  
\\
&= \frac{1}{2} \left( \int_{\Rn} u(\lambda x) f( u (x/\lambda)) \dx + \int_{\Rn} u (x/ \lambda) f( u(\lambda x) ) \dx\right)
\\
&\qquad - \frac{1}{2} f(0)\int_{\lambda \Omega \setminus  \Omega/ \lambda} u (x/ \lambda) \dx + \frac{1}{2}\int_{\lambda \Omega \setminus  \Omega/ \lambda} u (x/ \lambda) \Ld u(\lambda x) \dx  
\\
&:= I_{\lambda,1}- I_{\lambda,2} + I_{\lambda,3}
\end{align*}
where we have used $\supp u \subset \bar\Omega$. 
Now we find the derivatives of $I_{\lambda, i}$, $i= 1,2,3$ separately. 

\textbf{Derivative of $I_{\lambda, 1}$:}
Using the identity $af(b) +bf(a) = af(a) + bf(b)-(a-b)(f(a) - f(b))$ we have
\begin{align}\label{BZN nolip}
I_{\lambda, 1}&=\frac{1}{2} \left( \int_{\Rn} u(\lambda x) f( u (x/\lambda)) \dx + \int_{\Rn} u (x/ \lambda) f( u(\lambda x) ) \dx\right) \nonumber
\\
&=\frac{1}{2} \left( \int_{\Rn} u(\lambda x) f( u (\lambda x)) \dx + \int_{\Rn} u (x/ \lambda) f( u(x/ \lambda) ) \dx\right) \nonumber
\\
& \qquad- \frac{1}{2}\int_{\Rn} \left(u(\lambda x) - u (x/ \lambda ) \right) \left( f( u(\lambda x) )  - f( u (x/ \lambda ) ) \right)\dx \nonumber
\\
&= \frac{\lambda^n + \lambda^{-n}}{2} \int_{\Rn} uf(u) \dx - \frac{1}{2}\int_{\Rn} \left(u(\lambda x) - u (x/ \lambda ) \right) \left( f( u(\lambda x) )  - f( u (x/ \lambda ) ) \right)\dx.
\end{align}
Since $f$ is Lipschitz, by Lemma \ref{L2 bound} we have
\begin{align*}
&\lim_{\lambda \rightarrow 1^+} \frac{1}{\lambda-1} \left|\int_{\Rn} \left(u(\lambda x) - u (x/ \lambda ) \right) \left( f( u(\lambda x) )  - f( u (x/ \lambda ) ) \right)\dx \right|
\\
&\leq C\lim_{\lambda \rightarrow 1^+} \frac{1}{\lambda-1} \int_{\Rn} \left(u(\lambda x) - u (x/ \lambda ) \right)^2 \dx 
\\
&\leq C\lim_{\lambda \rightarrow 1^+} \frac{1}{\lambda^2-1} \int_{\Rn} \left(u(\lambda^2 x) - u (x ) \right)^2 \dx 
\\
&= 0.
\end{align*}
Therefore, 
\begin{equation}\label{bdfinal 1}
\frac{\rmd}{\rmd \lambda} \Big|_{\lambda = 1^+} I_{\lambda, 1} = 0.
\end{equation}
\textbf{Derivative of $I_{\lambda, 2}$:} By Theorem \ref{bd-HSLS} $|u(x)| \leq C \ell^{1/2} \dist(x, \partial \Omega)$. Therefore,
\begin{align*}
|I_{\lambda, 2}| &= \left| \frac{1}{2} f(0)\int_{\lambda \Omega \setminus  \Omega/ \lambda} u (x/ \lambda) \dx \right| 
\\
&\leq C \sup_{x \in \lambda \Omega \setminus  \Omega/ \lambda} \ell^{1/2} \dist(x/\lambda, \partial \Omega)\int_{\lambda \Omega \setminus  \Omega/ \lambda}\dx
\\
&\leq  C \left( \sup_{x \in \lambda \Omega \setminus  \Omega/ \lambda} \ell^{1/2} \dist(x/\lambda, \partial \Omega) \right) (\lambda^n - \lambda^{-n})|\Omega|.
\end{align*}
Since $I_{1,2}=0$ and  $\sup_{x \in \lambda \Omega \setminus  \Omega/ \lambda} \ell^{1/2} \dist(x/\lambda, \partial \Omega)\rightarrow 0$ as $\lambda \rightarrow 1^+$, we have
\begin{equation}\label{bdfinal 2}
\frac{d}{d \lambda} \Big|_{\lambda = 1^+} I_{\lambda, 2} = 0.
\end{equation}
\textbf{Derivative of $I_{\lambda, 3}$:} Since $\Omega$ is strictly star shaped, for each $\theta \in S^{n-1}$ there exists a unique $r_{\theta}$ such that $r_\theta \theta \in \partial \Omega$. Writing $I_{\lambda, 3}$ in spherical coordinates and using the change of variables $t = r/ r_\theta$ 
\begin{align}\label{I3}
I_{\lambda, 3} &= \frac{1}{2}\int_{S^{n-1}} \int_{r_\theta/\lambda}^{r_\theta\lambda} u (r \theta/ \lambda) \Ld u(\lambda r \theta) r^{n-1} \dr \rmd\theta  \nonumber
\\
 &= \frac{1}{2}\int_{S^{n-1}} \int_{1/\lambda}^{\lambda} u (r_\theta t  \theta/ \lambda) \Ld u(\lambda r_\theta t \theta) (r_\theta t)^{n-1} r_\theta \dt \rmd\theta  \nonumber
 \\
 &= \frac{1}{2}\int_{\partial \Omega} (x \cdot \nu) \left( \int_{1/\lambda}^{\lambda} u (tx/ \lambda) \Ld u(\lambda tx) t^{n-1} \dt \right) \rmd\sigma(x) ,
\end{align}
where we have used the change of variables $S^{n-1} \mapsto \partial \Omega$ which is unique because of the strict star shapedness of $\Omega$ and
$$r_\theta^{n-1} \rmd\theta = \left( \frac{x}{|x|}\cdot \nu\right)\rmd\sigma = \frac{1}{r_\theta}(x \cdot \nu)\rmd\sigma.$$
Now we evaluate the inner integral in \eqref{I3}. Fix $x_0 \in \partial \Omega$. By substituting $t$ by $\lambda^t$ we have
$$\int_{1/\lambda}^{\lambda} u (tx_0/ \lambda) \Ld u(\lambda tx_0) t^{n-1} \dt = \log \lambda \int_{-1}^{1} u (\lambda^{t-1}x_0) \Ld u(\lambda^{t+1}x_0) \lambda^{tn} \dt.$$
Since $\Omega$ is $C^{1,1}$, for any $r\in (1/2, 3/2)$
$$\delta(rx_0) =|1-r|x_0 \cdot \nu(x_0) + C(1-r)^2.$$
By strictly star shapedness of $\Omega$, $x \cdot \nu(x_0) \geq c_0 >0$ for some constant $c_0$ independent of $x_0$. Therefore there exists a constant $C>1$ independent of $x_0$ such that
$$\frac{1}{C}|r -1||x_0| \leq \delta(rx_0) \leq {C}|r -1||x_0|.$$
Then it is easy to see that for any $t\in (-1,1)$
$$\lim_{\lambda \rightarrow 1^+} \frac{\log \lambda }{\lambda-1} \times  \frac{\ell^{1/2}(\delta(\lambda^{t-1}x_0))}{\ell^{1/2}(\delta(\lambda^{t+1}x_0))}\times\lambda^{tn} = 1.$$
By Proposition \ref{bd estimate} (b) and Theorem \ref{bd-HSLS} $\lim_{\lambda \rightarrow 1^+} \frac{1}{\lambda-1} \int_{1/\lambda}^{\lambda} u (tx_0/ \lambda) \Ld u(\lambda tx_0) t^{n-1} \dt$ exists and by Dominated convergence theorem, Proposition \ref{bd estimate} (a) and Theorem \ref{bd-HSLS}
\begin{align*}
&\quad \, \lim_{\lambda \rightarrow 1^+} \frac{\log \lambda }{\lambda-1} \int_{-1}^{1} u (\lambda^{t-1}x_0) \Ld u(\lambda^{t+1}x_0) \lambda^{tn} \dt 
\\
&= \lim_{\lambda \rightarrow 1^+} \frac{\log \lambda }{\lambda-1} \int_{-1}^{1} \frac{u (\lambda^{t-1}x_0)}{\ell^{1/2}(\delta(\lambda^{t-1}x_0))} \left( \ell^{1/2}(\delta(\lambda^{t+1}x_0))\Ld u(\lambda^{t+1}x_0) \right) \frac{\ell^{1/2}(\delta(\lambda^{t-1}x_0))}{\ell^{1/2}(\delta(\lambda^{t+1}x_0))}\lambda^{tn} \dt 
\\
&= -4v(x_0)^2.
\end{align*}
Then, from \eqref{I3} we have
\begin{equation}\label{bdfinal_3}
\frac{\rmd}{\rmd \lambda} \Big|_{\lambda = 1^+} I_{\lambda, 3} = -2\int_{\partial \Omega} (x \cdot  \nu) (v(x))^2 \rmd\sigma(x).
\end{equation}
From \eqref{bdfinal 1}, \eqref{bdfinal 2} and \eqref{bdfinal_3} we obtain,
$$\frac{\rmd}{\rmd \lambda} \Big|_{\lambda = 1^+} I_\lambda= -2\int_{\partial \Omega} (x \cdot  \nu) (v(x))^2 \rmd\sigma(x).$$
\end{proof}
\begin{prop}\label{poh 2}
Let $\Omega$ be a bounded $C^{1,1}$ domain strictly star shaped with respect to the origin, $u$ be a solution to \eqref{e1-semilin} where $f$ is locally Lipschitz. Then the following identity holds
$$\lim_{\lambda \rightarrow 1^+} \frac{1}{\lambda - 1} \int_{\Omega}(u_\lambda - u ) f(u) \dx = -\frac{n}{2} \int_{\Omega} uf(u) \dx + \int_{\Omega} u^2 \dx - \int_{\partial \Omega} \left( \frac{u}{\ell^{1/2}(\delta)}\right)^2 (x \cdot \nu) \rmd\sigma(x).$$
\end{prop}
\begin{proof}
Using Lemma \ref{scaling lemma} we have for $\lambda >1$,
\begin{align*}
\int_{\Omega}u_\lambda f(u) \dx &= \int_{\Rn} u(\lambda x) \Ld u(x) \dx
\\
&= \lambda^{-\frac{n}{2}}\int_{\Rn} u_{\sqrt{\lambda}}(x) \Ld u\left(\frac{x}{\sqrt{\lambda}} \right)\dx
\\
&= \lambda^{-\frac{n}{2}}\int_{\Rn} u_{\sqrt{\lambda}}(x) \left( \Ld u_{\frac{1}{\sqrt{\lambda}}}(x) + \log \lambda \,  u_{\frac{1}{\sqrt{\lambda}}}(x) \right)\dx
\\
&= \lambda^{-\frac{n}{2}}\int_{\Rn} u_{\sqrt{\lambda}}(x)  \Ld u_{\frac{1}{\sqrt{\lambda}}}(x) \dx +  \lambda^{-\frac{n}{2}} \log \lambda \int_{\Rn}  u_{\sqrt{\lambda}}(x)  u_{\frac{1}{\sqrt{\lambda}}}(x)\dx.
\end{align*}
By  Lemma \ref{poh bd final}, derivative with respect to $\lambda$ at $1^+$ exists. Therefore,
\begin{align}\label{poh 2 e1}
\lim_{\lambda \rightarrow 1^+} \frac{1}{\lambda - 1} \int_{\Omega}(u_\lambda - u ) f(u) \dx &= -\frac{n}{2} \int_{\Rn} u \Ld u \dx +  \frac{\rmd}{\rmd \lambda} \Big|_{\lambda = 1^+} \int_{\Rn} u_{\sqrt{\lambda}}(x)  \Ld u_{\frac{1}{\sqrt{\lambda}}}(x) \dx +\int_{\Omega}  u^2\dx \nonumber
\\
&=  -\frac{n}{2} \int_{\Omega} uf(u) \dx + \int_{\Omega} u^2 \dx  +  \frac{\rmd}{\rmd \lambda} \Big|_{\lambda = 1^+} \int_{\Rn} u_{\sqrt{\lambda}}(x)  \Ld u_{\frac{1}{\sqrt{\lambda}}}(x) \dx,
\end{align}
where we have used that $$\frac{\rmd}{\rmd \lambda} \Big|_{\lambda = 1^+} \lambda^{-\frac{n}{2}} \log \lambda \int_{\Rn}  u_{\sqrt{\lambda}}(x)  u_{\frac{1}{\sqrt{\lambda}}}(x)\dx = \lim\limits_{\lambda \rightarrow 1^+} \frac{\lambda^{-\frac{n}{2}} \log \lambda}{\lambda-1} \int_{\Rn}  u_{\sqrt{\lambda}}(x)  u_{\frac{1}{\sqrt{\lambda}}}(x)\dx = \int_{\Omega}  u^2\dx .$$
By Lemma \ref{poh bd final},
$$\frac{\rmd}{\rmd \lambda} \Big|_{\lambda = 1^+} \int_{\Rn} u_{\sqrt{\lambda}}(x)  \Ld u_{\frac{1}{\sqrt{\lambda}}}(x) \dx = \frac{1}{2}\frac{\rmd}{\rmd \lambda} \Big|_{\lambda = 1^+} \int_{\Rn} u_{{\lambda}}(x)  \Ld u_{\frac{1}{{\lambda}}}(x) \dx = -\int_{\partial \Omega}  v^2 (x \cdot \nu) \rmd\sigma(x).$$
Substituting this in \eqref{poh 2 e1} gives us the desired identity.
\end{proof}

\begin{prop}\label{poh 1}
Let $\Omega$ be a bounded $C^{1,1}$ domain strictly star shaped with respect to the origin, $u$ be a solution to \eqref{e1-semilin} where $f$ is locally Lipschitz. Then the following identity holds
$$\lim_{\lambda \rightarrow 1^+} \frac{1}{\lambda - 1} \int_{\Omega}(u_\lambda(x) - u(x) ) f(u(x)) \dx = -n\int_{\Omega} F(u(x))\dx.$$
\end{prop}
\begin{proof}
By Taylor series expansion of $F$ at $u_\lambda$,
$$ -\frac{C}{2}|u_\lambda - u|^2 \leq F(u_\lambda) -\ F(u) - f(u) (u_\lambda - u)  \leq \frac{C}{2}|u_\lambda - u|^2, $$
where $C$ is a constant depending on the Lipschitz constant of $f$. Integrating with respect to $x$ over $\Omega$, dividing by $\lambda -1$ and taking limit we have by Lemma \ref{L2 bound},
\begin{align*}
\lim_{\lambda \rightarrow 1^+} \frac{1}{\lambda - 1} \int_{\Omega}(u_\lambda(x) - u(x) ) f(u(x)) \dx &= \lim_{\lambda \rightarrow 1^+}\frac{1}{\lambda-1}\int_{\Omega} (F(u(\lambda x)) - F(u(x)) \dx
\\
&= \lim_{\lambda \rightarrow 1^+}\frac{\lambda^{-n} - 1}{\lambda-1}\int_{\Omega} F(u(x)) \dx
\\
&=-n\int_{\Omega} F(u(x)) \dx,
\end{align*}
where we have used $F(0) = 0$ and $u=0$ in $\Rn \setminus \Omega$.
\end{proof}

\begin{proof}[Proof of Theorem \ref{poh thm}]
First we show that any weak solution is a classical solution. By \cite[Theorem 1.1]{CLS24} it is enough to show that $u\in \mathcal{L}_{\rm loc}^{1+\epsilon}(\Omega)$ for some $\epsilon>0$. By \cite[Theorem 1.2]{BRSS26}, $u\in \mathcal{L}_{\rm loc}^{\beta}(\Omega)$ for some $\beta \in (0,1)$. Since $f$ is locally Lipschitz, $f(u(\cdot)) \in \mathcal{L}_{\rm loc}^{\beta}(\Omega)$. By \cite[Corollary 4.16]{CLS24}, there exist $\alpha \in (0,1)$ depending on $n$ such that $u \in \mathcal{L}_{\rm loc}^{\beta+\alpha}(\Omega)$. Repeating this $k$ times, where $k$ is the smallest positive integer such that $\beta + k \alpha >1$, we get $u\in \mathcal{L}_{\rm loc}^{1+\epsilon}(\Omega)$ for some $\epsilon>0$.

If $\Omega$ is strictly star shaped with respect to the origin, then by Propositions \ref{poh 2} and \ref{poh 1}, \eqref{poh thm eqn} holds.
Now suppose $\Omega$ is strictly star shaped with respect to a point $z_0 \neq 0$. Then, $\Omega$ is strictly star shaped with respect to all points $z$ in a neighbourhood of $z_0$. Then making a translation and using the formula for strictly star shaped domains with respect to the origin, we get 
$$-n\int_{\Omega} F(u) \dx = -\frac{n}{2} \int_{\Omega} uf(u) \dx + \int_{\Omega} u^2 \dx - \int_{\partial \Omega} \left( \frac{u}{\ell^{1/2}(\delta)}\right)^2 (x-z) \cdot \nu \rmd\sigma(x),$$
for each $z$ in a neighbourhood of $z_0$. This yields
$$\int_{\partial \Omega} \left( \frac{u}{\ell^{1/2}(\delta)}\right)^2  \nu_i \rmd\sigma(x) = 0,$$ for all $i = 1,2,\dots, n$. Adding a linear combination of this to the previous equation we get
$$-n\int_{\Omega} F(u) \dx = -\frac{n}{2} \int_{\Omega} uf(u) \dx + \int_{\Omega} u^2 \dx - \int_{\partial \Omega} \left( \frac{u}{\ell^{1/2}(\delta)}\right)^2 (x \cdot \nu) \rmd\sigma(x).$$

\end{proof}

From the proof of Proposition \ref{poh bd final}, if we relax the local Lipschitz property of $f$ and let $f(t)=\sigma t \log|t|$, then we get the following.
\begin{lem}\label{BZN}
Let $\Omega$ be a bounded $C^{1,1}$ domain strictly star shaped with respect to the origin, $u$ be a solution to \eqref{e1-semilin} and $f(t)=\sigma t \log|t|$, $\sigma>0$. Define
$$I_\lambda = \int_{\Rn} u_\lambda(x) \Ld u_{1/\lambda} (x) \dx.$$
Then
$$\frac{d}{d \lambda} \Big|_{\lambda = 1^+} \left[I_{\lambda} + \frac{1}{2} \int_{\Rn} \left(u(\lambda x) - u (x/ \lambda ) \right) \left( f( u(\lambda x) )  - f( u (x/ \lambda ) ) \right)\dx \right]= -2\int_{\partial \Omega} (x \cdot \nu) (v(x))^2 \rmd\sigma(x).$$
\end{lem}
\begin{proof}
We divide $I_\lambda$ into $I_{\lambda,1}, I_{\lambda,2}, I_{\lambda,3}$ as before. The calculations of $I_{\lambda,2}, I_{\lambda,3}$ remains the same. From \eqref{BZN nolip}, we get
$$\frac{\rmd}{\rmd \lambda} \Big|_{\lambda = 1^+} \left[ I_{\lambda, 1} + \frac{1}{2}\int_{\Rn} \left(u(\lambda x) - u (x/ \lambda ) \right) \left( f( u(\lambda x) )  - f( u (x/ \lambda ) ) \right)\dx \right]= 0.$$
Combining this with \eqref{bdfinal 2} and \eqref{bdfinal_3} we get the result.
\end{proof}

\begin{prop}\label{BZN poh}
Let $\Omega$ be a strictly star shaped bounded $C^{1,1}$ domain with respect to the origin, $f(u) = \sigma u \log|u|$, $\sigma>0$ and $u$ be a bounded weak solution of \eqref{e1-semilin}. Then $u/\ell^{\frac{1}{2}} (\delta) \in \mathcal{L}^\alpha(\bar \Omega)$ for some $\alpha \in \left(0, \frac{1}{2}\right)$ and the following identity holds
\begin{equation}\label{BZN poh eqn}
2n\int_{\Omega} F(u) \dx -n \int_{\Omega} uf(u)\dx + 2\int_{\Omega}u^2\dx = 2 \int_{\partial \Omega} \left( \frac{u}{\ell^{1/2}(\delta)} \right)^2 (x \cdot \nu) \,\rmd \sigma(x),
\end{equation}
where $F(t) = \int_0^t f$ and $\nu$ is the outward unit normal to $\partial \Omega$.
\end{prop}
\begin{proof}
Since $f$ is log Lipschitz, by the same argument as in proof of Theorem \ref{poh thm}, $u$ is a classical solution.
From Lemma \ref{BZN} with $\sqrt{\lambda}$ and the proof of Proposition \ref{poh 2}, it is easy to see that
\begin{align*}
& \lim_{\lambda \rightarrow 1^+} \frac{1}{\lambda - 1} \left[ \int_{\Omega}(u_\lambda - u ) f(u) \dx  + \frac{1}{2}  \lambda^{-\frac{n}{2}}\int_{\Rn} \left(u(\sqrt{\lambda} x) - u (x/ \sqrt{\lambda} ) \right) \left( f( u(\sqrt{\lambda} x) )  - f( u (x/ \sqrt{\lambda} ) ) \right)\dx \right]
 \\
& \qquad =  -\frac{n}{2} \int_{\Omega} uf(u) \dx + \int_{\Omega} u^2 \dx - \int_{\partial \Omega} \left( \frac{u}{\ell^{1/2}(\delta)}\right)^2 (x \cdot \nu) \rmd\sigma(x) .
\end{align*}
By a change of variables we then have
\begin{align*}
& -\frac{n}{2} \int_{\Omega} uf(u) \dx + \int_{\Omega} u^2 \dx - \int_{\partial \Omega} \left( \frac{u}{\ell^{1/2}(\delta)}\right)^2 (x \cdot \nu) \rmd\sigma(x)
\\
&\qquad =   \lim_{\lambda \rightarrow 1^+} \frac{1}{\lambda - 1} \left[ \int_{\Omega}(u_\lambda - u ) f(u) \dx  +  \frac{1}{2}  \int_{\Omega} \left(u(\lambda x) - u (x) \right) \left( f( u(\lambda x) )  - f( u (x) ) \right)\dx\right]
\\
&\qquad=
 \frac{1}{2} \lim_{\lambda \rightarrow 1^+} \frac{1}{\lambda - 1}  \int_{\Rn} \left(u(\lambda x) - u (x) \right) \left( f( u(\lambda x) )  + f( u (x) ) \right)\dx.
\end{align*}
Claim: For $a,b \in \R$ and $f(u) = \sigma u \log|u|$ and $F(u) = \int_0^u f(t)\dt$, there exists a constant $C>0$ such that 
$$\left|F(a) - F(b) - \frac{1}{2} (a-b) (f(a) + f(b)) \right|\leq C|a-b|^2$$

If $a=b$ then the claim is true. Therefore, we assume $|a-b|\neq 0$.
Define $E_f(a,b) := \int_b^a f(t) \dt - \frac{1}{2} (a-b) (f(a) + f(b))$. For $f(t) = \sigma t \log |t|$, it is easy to see that $E_f(ca,cb)=c^2E_f(a,b)$ for any $c>0$. Therefore,
\begin{align*}
\left|F(a) - F(b) - \frac{1}{2} (a-b) (f(a) + f(b)) \right| &= |E_f(a,b)|
\\
&= \left|E_f\left(|a-b|\frac{a}{|a-b|}, |a-b|\frac{b}{|a-b|}\right)\right|
\\
&=|a-b|^2 \left|E_f\left(\frac{a}{|a-b|},\frac{b}{|a-b|}\right)\right|
\\
&\leq |a-b|^2 \sup_{|\alpha-\beta|=1}\left|E_f\left(\alpha, \beta \right)\right|.
\end{align*}
Since $E_f$ is continuous, $E_f(\alpha, \beta) < C$ for $|\alpha| \leq 2$, $|\alpha-\beta|=1$. If $|\alpha| >2$, $|\alpha-\beta|=1$ then by trapezoidal error bound,
$$|E_f(\alpha, \beta)| \leq \frac{|\alpha-\beta|^3}{12}|f''(\xi)|= \frac{\sigma}{12|\xi|}\leq C,$$
for some $\xi$ between $\alpha, \beta$, where we have used $|\xi| \geq 1$. Therefore, $\sup_{|\alpha-\beta|=1}\left|E_f\left(\alpha, \beta \right)\right| \leq C$ and the claim is true.

Using the claim, following the proof of Proposition \ref{poh 1} we obtain,
\begin{align*}
\frac{1}{2} \lim_{\lambda \rightarrow 1^+} \frac{1}{\lambda - 1}  \int_{\Rn} \left(u(\lambda x) - u (x) \right) \left( f( u(\lambda x) )  + f( u (x) ) \right)\dx &= \lim_{\lambda \rightarrow 1^+}\frac{1}{\lambda-1}\int_{\Omega} \left(F(u(\lambda x)) - F(u(x)) \right) \dx
\\
&= \lim_{\lambda \rightarrow 1^+}\frac{\lambda^{-n} - 1}{\lambda-1}\int_{\Omega} F(u(x) \dx
\\
&=-n\int_{\Omega} F(u(x)) \dx.
\end{align*}
Hence, \eqref{BZN poh eqn} holds.
\end{proof}

\begin{proof}[Proof of Corollary \ref{cor2}]
Let $u$ be a nontrivial bounded weak solution of \eqref{appli}. Define $f(u) = \sigma u \log|u|$, where $\sigma > \frac{4}{n}$. 
By translation, we can assume $\Omega$ is strictly star shaped with respect to the origin. By Proposition \ref{BZN poh},
$$-n\int_{\Omega} F(u) \dx = -\frac{n}{2} \int_{\Omega} uf(u) \dx + \int_{\Omega} u^2 \dx - \int_{\partial \Omega} \left( \frac{u}{\ell^{1/2}(\delta)}\right)^2 x \cdot \nu \rmd\sigma(x).$$
Since $\Omega$ is star shaped with respect to origin, $x\cdot\nu(x)\geq 0$ for any $x \in \partial \Omega$, therefore
$$n \int_{\Omega} u f(u) \dx \leq 2\int_{\Omega} u^2 \dx + 2n\int_{\Omega}F(u) \dx, $$ which implies $\sigma \leq \frac{4}{n}$, contradicting our hypothesis. Hence, $u\equiv 0$.
\end{proof} 
\bigskip
\appendix

\section{Proof of Lemmas \ref{bar-subsol} and \ref{1D bound}}\label{Appen}
In this appendix, we give the proofs of Lemmas \ref{bar-subsol} and \ref{1D bound}.
Lemma \ref{bar-subsol} studies the behaviour of $\Ld \ell^{1/2}(\dist(x, \partial B_r)) \mathbbm{1}_{B_r}$ in $B_r $  where $r>0$ is small enough.

\begin{proof}[Proof of Lemma \ref{bar-subsol}]
Let $x\in B_r$, $d:= r-|x|$. Since $\varphi_1\in C^{0,1}(B_r)$, $\Ld \varphi_1$ is defined pointwise in $B_r$. 
First we prove the upper bound. Suppose $r \leq 0.1$, then $\varphi_1(x+z) =0$ for $|z|>1$. Therefore,
\begin{align*}
\Ld \varphi_1 (x) &= c_n\int_{B_1} \frac{\varphi_1(x) - \varphi_1(x+z) }{|z|^n} \dz + \varrho_n \ell^{1/2}(r-|x|)
\\
&= c_n\int_{|z|<d/2} \frac{\ell^{1/2}(r-|x|) - \ell^{1/2}(r-|x+z|) }{|z|^n} \dz 
\\
&\qquad + c_n\int_{1>|z|\geq d/2} \frac{\varphi_1(x) - \varphi_1(x+z) }{|z|^n} \dz + \varrho_n \ell^{1/2}(r-|x|)
\\
&\leq \frac{2c_n}{d}\int_{|z|<d/2} |z|^{-n+1} \dz + c_n\int_{1>|z|\geq d/2} \frac{\varphi_1(x) - \varphi_1(x+z) }{|z|^n} \dz + C
\\
&\leq C + c_n\int_{1>|z|\geq d/2} \frac{\varphi_1(x) - \varphi_1(x+z) }{|z|^n} \dz,
\end{align*}
where the inequality in the third line follows from Lemma \ref{ell ineq}, and the constant $C$ is independent of $r$. Since $\ell \leq 1$, $C \leq C \ell^{-1/2}(r)$. Now it is enough to prove that 
\begin{equation}\label{4.1 e0}
c_n\int_{1>|z|\geq d/2} \frac{\varphi_1(x) - \varphi_1(x+z) }{|z|^n} \dz \leq  C \ell^{-1/2}(r),
\end{equation} 
for some constant $C$ independent of $r$.

\textbf{Case-1:} $d \geq r/4$
\begin{align*}
c_n\int_{1>|z|\geq d/2} \frac{\varphi_1(x) - \varphi_1(x+z) }{|z|^n} \dz &\leq  c_n\varphi_1(x) \int_{1>|z|\geq d/2} |z|^{-n}\dz
\\
&\leq 2 \ell^{1/2}(d) \log(2/d)
\\
&\leq 2\ell^{-1/2}(d) +C 
\\
&\leq C\ell^{-1/2}(r/4)
\\
&\leq C\ell^{-1/2}(r),
\end{align*}
where we have used $c_n =\frac{2}{|S^{n-1}|}$ and the last inequality follows from Lemma \ref{ell hom}.

\textbf{Case-2:} $d < r/4$

In this case, performing same calculations as in Case-1, we get
\begin{align}\label{4.1 e1}
c_n\int_{1>|z|\geq d/2} \frac{\varphi_1(x) - \varphi_1(x+z) }{|z|^n} \dz &\leq  2\ell^{-1/2}(d) + C -c_n\int_{1>|z|\geq d/2} \frac{ \varphi_1(x+z) }{|z|^n} \dz.
\end{align}
Let $y=x+z$. If $|y| \leq r-2d$, then
$$|z|=|y-x| \geq |x| - |y| \geq (r-d) - (r-2d) = d \geq d/2,$$
and
$$|z| = |y-x|\leq |y| + |x| \leq r-2d+r\leq 2r \leq 1.$$
Therefore 
$\{z : |x+z| \leq r-2d \}  \subset \{ z: 1 >|z|\geq d/2 \} $, and
\begin{align}\label{4.1 e2}
c_n\int_{1>|z|\geq d/2} \frac{ \varphi_1(x+z) }{|z|^n} \dz &\geq c_n\int_{|y| \leq r-2d} \frac{ \varphi_1(y) }{|y-x|^n} \dy \nonumber
\\
&= c_n\int_{|y| \leq r-2d} \frac{ \ell^{1/2}(r-|y|) }{|y-x|^n} \dy \nonumber
\\
&\geq c_n\int_{|y| \leq r-2d} \frac{ \ell^{1/2}(r-2d-|y|) }{|x-y|^n} \dy.
\end{align}
By similar calculations as we did in \eqref{LB}, we have
\begin{align}\label{4.1 e3}
c_n\int_{|y| \leq r-2d} \frac{ \ell^{1/2}(r-2d-|y|) }{|x-y|^n} \dy &\geq \int_{d}^{r-2d} \ell^{1/2}(t) \left[ \frac{1}{t} - \frac{d}{t^2} - \frac{n-1}{r-2d} \right]\dt \nonumber
\\
&\geq \int_{d}^{r-2d}   \frac{\ell^{1/2}(t)}{t}  \dt -1 - (n-1) \nonumber
\\
&\geq 2\ell^{-1/2} (d) - 2\ell^{-1/2}(r-2d) - n \nonumber
\\
&\geq 2\ell^{-1/2} (d) - 2\ell^{-1/2}(r/2) - n \nonumber
\\
&\geq 2\ell^{-1/2} (d) - C\ell^{-1/2}(r) .
\end{align}
\eqref{4.1 e0} follows from \eqref{4.1 e1}, \eqref{4.1 e2} and \eqref{4.1 e3}, completing the proof of the upper bound.

Now we prove the lower bound. Similar calculations as before yields,
\begin{align}\label{4.1 e4}
\Ld \varphi_1 (x) &= c_n\int_{B_1} \frac{\varphi_1(x) - \varphi_1(x+z) }{|z|^n} \dz + \varrho_n \ell^{1/2}(r-|x|) \nonumber
\\
&\geq -\frac{2c_n}{d}\int_{|z|<d/2} |z|^{-n+1} \dz + c_n\int_{1>|z|\geq d/2} \frac{\varphi_1(x) - \varphi_1(x+z) }{|z|^n} \dz - C \nonumber
\\
&\geq -C + c_n\int_{1>|z|\geq d/2} \frac{\varphi_1(x) - \varphi_1(x+z) }{|z|^n} \dz \nonumber
\\
&\geq -C + 2 \ell^{1/2}(d)\log(2/d) - c_n\int_{1>|z|\geq d/2} \frac{ \varphi_1(x+z) }{|z|^n} \dz \nonumber
\\
&\geq -C + 2 \ell^{-1/2}(d)- c_n\int_{1>|z|\geq d/2} \frac{ \varphi_1(x+z) }{|z|^n} \dz .
\end{align}
\textbf{Case-1:} $d \geq r/4$
\begin{align*}
c_n\int_{1>|z|\geq d/2} \frac{\varphi_1(x+z) }{|z|^n} \dz &\leq  c_n\ell^{1/2}(r) \int_{2r>|z|\geq d/2} |z|^{-n}\dz
\\
&\leq 2\ell^{1/2}(r) \log(4r/d) \leq 2 \log 16,
\end{align*}
where we have used $c_n =\frac{2}{|S^{n-1}|}$. Since $d \leq r$, $\ell^{-1/2} (d) \geq  \ell^{-1/2} (r) $. Therefore, from \eqref{4.1 e4}, for $r$ small enough, 
$$\Ld \varphi_1 \geq \tilde C \ell^{-1/2} (r). $$
\textbf{Case-2:} $d < r/4$

Let $y = x+z$. Then,
\begin{align*}
c_n\int_{1>|z|\geq d/2} \frac{\varphi_1(x+z) }{|z|^n} \dz &=  c_n\int_{ \{1>|y-x|\geq d/2\} \cap \{ |y|\leq r \}} \frac{\varphi_1(y) }{|x-y|^n} \dy
\\
&\leq  c_n\int_{ \{ 1>|y-x|\geq d/2\} \cap \{r\geq|y|>r-2d \}} \frac{\varphi_1(y) }{|x-y|^n} \dy
\\
& \qquad + c_n\int_{ \{ 1>|y-x|\geq d/2\} \cap \{ |y| \leq r-2d\}} \frac{\varphi_1(y) }{|x-y|^n} \dy
\\
&:= I_1 + I_2.
\end{align*}
It is easy to see that $I_1 \leq C$ for some constant $C>0$. Substituting $t = r-|y|$ we have,
\begin{align*}
I_2 &= c_n\int_{ \{ 1>|y-x|\geq d/2\} \cap \{ |y| \leq r-2d\}} \frac{\varphi_1(y) }{|x-y|^n} \dy
\\
&= \int_{2d}^r \ell^{1/2}(t) \left[ c_n \int_{\partial B_{r-t} } \frac{\rmd \sigma(y)}{|x-y|^n}\right] \dt.
\end{align*}
Since $|x|= r-d > r-t $, by Lemma \ref{int formula}(b) the inner integral becomes
\begin{align*}
c_n \int_{\partial B_{r-t} } \frac{\rmd \sigma(y)}{|x-y|^n} &= \frac{2(r-t)^{n-1}}{|x|^n - (r-t)^2|x|^{n-2}}
\\
&= \left(  \frac{r-t}{r-d}\right)^{n-2}\frac{2(r-t)}{(t-d)(2r-t-d)}
\\
&\leq  \frac{1}{t-d} + \frac{1}{2r-d-t}
\\
&\leq \frac{1}{t} + \frac{d}{t(t-d)} + \frac{1}{r-d}
\\
&\leq \frac{1}{t} + \frac{2d}{t^2} + \frac{4}{3r}.
\end{align*}
Therefore,
\begin{align*}
I_2 &\leq \int_{2d}^r \frac{\ell^{1/2}(t)}{t} \dt + 2d \int_{2d}^r \frac{\ell^{1/2}(t)}{t^2} \dt +C
\\
&\leq 2\ell^{-1/2}(d) -2\ell^{-1/2}(r) +C,
\end{align*}
which gives us
$$c_n\int_{1>|z|\geq d/2} \frac{\varphi_1(x+z) }{|z|^n} \dz \leq 2\ell^{-1/2}(d) -2\ell^{-1/2}(r) +C.$$
Substituting this in \eqref{4.1 e4} and choosing $r$ small enough, we get the desired lower bound.
\end{proof}

\begin{lem}\label{counterex}
Let  $\varphi (x) = \mathbbm{1}_{B_r}(x) \ell^{1+ \gamma} (r-|x|)$ for any $\gamma\in (0,1)$ and $r < \rho_0 \leq 0.1$. Then there is a constant $C>0$ depending only on $n, r, \gamma$ such that for all $x \in B_r$
$$| \Ld \varphi (x) | \leq  C.$$
\end{lem}
\begin{proof}
Let $x\in B_r$, $d:= r-|x|$, and  $\Ld \varphi$ is defined pointwise in $B_r$. By similar calculations as in proof of Lemma \ref{bar-subsol}
\begin{align*}
|\Ld \varphi (x)|  &\leq C + \left| c_n\int_{1>|z|\geq d/2} \frac{\varphi(x) - \varphi(x+z) }{|z|^n} \dz \right|
\\
&\leq  C + \left| c_n \varphi(x) \int_{1>|z|\geq d/2} \frac{ \dz }{|z|^n}  \right| 
+ \left| c_n\int_{1>|z|\geq d/2} \frac{ \varphi(x+z) }{|z|^n} \dz \right|
\\
&\leq  C + \left| 2 \ell^{1 +\gamma}(d) \log (2/d) \right| 
+ \left|  c_n\int_{1>|z|\geq d/2} \frac{ \ell^{1+\gamma}(r - |x+z|) \mathbbm{1}_{B_r}(x+z) }{|z|^n} \dz \right|
\\
&\leq  C + \left| 2 \ell^{\gamma}(d)  \right| 
+ \left|  c_n\int_{2r>|z|\geq d/2} \frac{ \ell^{1+\gamma} (\min \{3|z|, r \} )}{|z|^n} \dz \right|
\\
&\leq  C + \left|  2 \int_{d/2}^{r/3} \frac{ \ell^{1+\gamma} (3t)}{t} \dt  + 2 \int_{r/3}^{2r} \frac{ \ell^{1+\gamma} (r)}{t} \dt\right|
\\
&\leq C + C|\ell^{\gamma}(r) | \leq C,
\end{align*}
where we have used the inequality $r-|x+z| \leq r-|x| +|z| = d+|z| \leq 3|z|$ in the fourth line.
\end{proof}

Now we give the proof of Lemma \ref{1D bound}.
\begin{proof}[Proof of Lemma \ref{1D bound}]
Without any loss of generality, we assume $e=e_1=(1,0,\dots,0)$.
Since $B_{\rho_0/2} \subset \{z\in \Rn : -\rho_0/2 \leq z_1 \leq \rho_0/2\}$ we have,
\begin{align*}
I(\tau)&=\left| \int_{B_{\rho_0/2}} \frac{ \ell^{1/2}(\tau)  -  \ell^{1/2}((\tau + e_1 \cdot z)_+)}{|z|^n}  \dz  \right|
\\
&\leq \left|\int_{-\rho_0/2 \leq z_1 \leq \rho_0/2} \frac{ \ell^{1/2}(\tau)  -  \ell^{1/2}((\tau + e_1 \cdot z)_+)}{|z|^n}  \dz\right|  
\\
&\qquad+  \left|\int_{\{-\rho_0/2 \leq z_1 \leq \rho_0/2\} \setminus B_{\rho_0/2}} \frac{\ell^{1/2}(\tau)  -  \ell^{1/2}((\tau + e_1 \cdot z)_+)}{|z|^n}  \dz \right|
\\
&\leq C\left|\int_{-\rho_0/2}^{\rho_0/2} \frac{ \ell^{1/2}(\tau)  -  \ell^{1/2}((\tau + t)_+)}{|t|}  \dt \right|  + C,
\end{align*}
where we get the last inequality by integrating the first term over $z_2, z_3, \dots ,z_n$ and for the second term we have used that $\ell$ is bounded.
It is now enough to show the following identity to be uniformly bounded:
$$ \int_{-\rho_0/2}^{\rho_0/2} \frac{ \ell^{1/2}(\tau)  -  \ell^{1/2}((\tau + t)_+)}{|t|}  \dt=\int_{0}^{\rho_0/2} \frac{ 2\ell^{1/2}(\tau)  -  \ell^{1/2}(\tau + t)-  \ell^{1/2}((\tau - t)_+)}{t}  \dt .$$
Using Lemma \ref{ell ineq} for $\beta = \frac{1}{2}$ on the interval $[0, \tau)$, we obtain 
\begin{align*}
&\left|\int_{0}^{\tau} \frac{ 2\ell^{1/2}(\tau)  -  \ell^{1/2}(\tau + t)-  \ell^{1/2}((\tau - t)_+)}{t}  \dt \right|
\\
&\leq \int_{0}^{\tau} \frac{ \left| [\ell^{1/2}(\tau)  -  \ell^{1/2}(\tau - t)] + [\ell^{1/2}(\tau)  -  \ell^{1/2}(\tau + t)] \right|}{t}  \dt
\\
&\leq \int_{0}^{\tau} \frac{2 t}{t \tau}  \dt \leq C.
\end{align*}
On the remaining interval $[\tau, \rho_0/2]$,
\begin{align*}
\left| \int_{\tau}^{\rho_0/2} \frac{ 2\ell^{1/2}(\tau)  -  \ell^{1/2}(\tau + t)}{t}  \dt  \right| &= \left|\int_{\tau}^{\rho_0/2} \frac{ 2\ell^{1/2}(\tau)  -  \ell^{1/2}(t)}{t}  \dt - \int_{\tau}^{\rho_0/2} \frac{ \ell^{1/2}(\tau +t)  -  \ell^{1/2}(t)}{t}  \dt\right|
\\
&\leq \left|\int_{\tau}^{\rho_0/2} \frac{ 2\ell^{1/2}(\tau)  -  \ell^{1/2}(t)}{t}  \dt \right| + \int_{\tau}^{\rho_0/2} \frac{ \tau}{t^2}  \dt
\\
&\leq \left|\int_{\tau}^{\rho_0/2} \frac{ 2\ell^{1/2}(\tau)  -  \ell^{1/2}(t)}{t}  \dt \right| + C,
\end{align*}
where we have used Lemma \ref{ell ineq} in the second line. To bound the first term, using the change of variable $s = 1/\ell(t)$ we have,
\begin{align*}
\left| \int_{\tau}^{\rho_0/2} \frac{ 2\ell^{1/2}(\tau)  -  \ell^{1/2}(t)}{t}  \dt \right| &= \left| -\int_{1/\ell(\tau)}^{1/\ell(\rho_0/2)}  \left[2\ell^{1/2}(\tau)  -  s^{-1/2} \right] \ds \right|
\\
&=\left| 2\ell^{1/2}(\tau) \left(\frac{1}{\ell(\tau)} - \frac{1}{\ell(\rho_0/2)} \right)- 2 \left(\frac{1}{\ell^{1/2}(\tau)} - \frac{1}{\ell^{1/2}(\rho_0/2)} \right) \right|
\\
&=\left| \frac{2}{\ell^{1/2}(\rho_0/2)}\left( 1- \frac{\ell^{1/2}(\tau)}{\ell^{1/2}(\rho_0/2)}\right)  \right|\\
&\leq \frac{2}{\ell^{1/2}(\rho_0/2)}.
\end{align*}
Hence $I(\tau)$ is uniformly bounded in $(0, \rho_0/2)$.
\end{proof}

\subsection*{AI statement} The argument in the proof of Theorem \ref{harnack} which appeared in \cite{CS09} was discovered with the help of Claude Opus. The author used the same tool to assist in extending the Pohozaev identity from locally Lipschitz $f$ to  $f(u) = \sigma u \log |u|$(Lemma \ref{BZN}, Proposition \ref{BZN poh}). Rest of the mathematical arguments in this article have come from the author. No AI tools have been used for typesetting. All mathematical statements, proofs, and computations have been independently verified by the author, who takes full responsibility for the content of the paper.

\subsection*{Acknowledgement}
The author thanks Anup Biswas for his guidance and several helpful discussions during the preparation of this article.

\subsection*{Data Availability}  This article has no associated data.
\medskip

\medskip


\end{document}